\documentclass[11pt,letterpaper]{article}
\usepackage[letterpaper,textwidth=6.45in,textheight=8.8in,headheight=15pt,headsep=17pt,top=1.13in]{geometry}
\usepackage[T1]{fontenc}
\usepackage[sc]{mathpazo}
\usepackage{amsmath,amsthm,amssymb,microtype,xcolor,fancyhdr,booktabs}
\definecolor{ink}{HTML}{162A3C}
\definecolor{teal}{HTML}{006460}
\definecolor{shade}{HTML}{526875}
\usepackage[colorlinks=true,allcolors=teal,
  pdftitle={Positive curvature and two submersions on the quaternionic projective product},
  pdfauthor={Kefeng Liu, Hao Xu, Yanhui Zhi},
  pdfsubject={Strictly positive sectional curvature and Riemannian submersions on the product of two quaternionic projective planes}]{hyperref}
\renewenvironment{abstract}{%
  \par\begingroup\small
  \setlength{\leftskip}{1.5em}\setlength{\rightskip}{1.5em}%
  \noindent{\bfseries\color{teal}Abstract.}\enspace\ignorespaces
}{\par\endgroup}
\makeatletter
\renewcommand\section{\@startsection{section}{1}{0pt}{-2.55ex plus -.7ex minus -.2ex}{1.1ex}{\Large\bfseries\color{teal}}}
\renewcommand\subsection{\@startsection{subsection}{2}{0pt}{-2ex plus -.5ex minus -.2ex}{.7ex}{\large\bfseries\color{ink}}}
\makeatother
\numberwithin{equation}{section}
\newtheorem{theorem}{Theorem}
\newtheorem{lemma}{Lemma}[section]
\newtheorem{prop}[lemma]{Proposition}
\newtheorem{cor}[lemma]{Corollary}
\allowdisplaybreaks[2]
\begin{document}
\color{ink}
\setlength{\abovedisplayskip}{6.4pt plus 2pt}
\setlength{\belowdisplayskip}{6.4pt plus 2pt}
\setlength{\abovedisplayshortskip}{3pt}
\setlength{\belowdisplayshortskip}{4pt}
\thispagestyle{empty}
\begingroup
\setlength{\parskip}{0pt}
\vspace*{-25pt}
\noindent\makebox[\linewidth]{\small\bfseries\color{teal}DECEMBER 2026}\par
\vspace{8pt}
{\centering\fontsize{23}{26.5}\selectfont\bfseries
Positive sectional curvature on $\mathbb{HP}^2\times\mathbb{HP}^2$\par}
\vspace{10pt}
\centerline{\large\textbf{Kefeng Liu, Hao Xu, Yanhui Zhi}\par}
\vspace{15pt}
\pdfbookmark[1]{Abstract}{abstract}
\begin{abstract}
We construct metrics of strictly positive sectional curvature on the product of two quaternionic projective planes. Both coordinate projections are Riemannian submersions onto the same base. After rescaling, the base metric approaches the standard symmetric metric. The product has real dimension $16$, the largest known to us for a product of two closed manifolds of positive dimension admitting strictly positive sectional curvature.
\end{abstract}
\endgroup

\section{Introduction}
\noindent Hopf's product conjecture asked whether there exits Riemannian metric of positive sectional curvature on $S^2\times S^2$. A landmark work of Brendle and Hung \cite{BH} provided the first construction of such a metric. Fang and Wu \cite{FW} subsequently gave a short and elegant construction.

Besides spheres, which other products of closed manifolds of positive dimension admit strictly positive sectional curvature? 
Liu and Xu \cite{LXCP} achieved this for $\mathbb{CP}^2\times\mathbb{CP}^2$, as well as for \(S^6\times\mathbb{RP}^{6}\) and \(S^6\times\mathbb{RP}^{7}\) \cite{LXRP}. We prove the quaternionic analogue.

\begin{theorem}\label{main}
There is a smooth metric of strictly positive sectional curvature on $\mathbb{HP}^2\times\mathbb{HP}^2$ for which both coordinate projections are Riemannian submersions onto the same Riemannian manifold $(\mathbb{HP}^2,b)$. After a constant rescaling the base metric can be chosen arbitrarily close in $C^\infty$ to the standard symmetric metric.
\end{theorem}

\begingroup\small
For small $r>0$ our metrics satisfy $c_*r^{20}\le\min\sec\le C_*r^{20}$ with $c_*,C_*>0$. The exponent reflects the perturbation sizes. Corollary~\ref{analytic} gives an analytic path with the base \eqref{basefinal} fixed, the inverse metric quadratic, and $\sec>0$ for small nonzero parameters. Each factor is a closed simply connected eight-manifold by the Hopf fibration $S^3\to S^{11}\to\mathbb{HP}^2$.

\smallskip\noindent{\bfseries\color{teal}Method.}\enspace{}
A projection is a Riemannian submersion precisely when pullback preserves inner products of covectors. We therefore fix both diagonal blocks of the inverse metric and vary only the mixed block. We use the moving-plane method of Brendle and Hung \cite{BH}, the group calculation and four-sphere construction of Li and Petersen \cite{LP}, and the height calculation of Liu and Xu \cite{LXCP}.

The diagonal Cheeger deformation leaves three compact families of flat planes. Two also occur in the complex case. The third comes from orthogonal great circles on a quaternionic projective line, a round four-sphere that varies in an eight-dimensional family. For these planes we construct a correction on a three-sphere. The signs from polarization and mixed differentiation cancel where the correction is needed.

For common geodesics we use two heights. At their simultaneous zeros a quadratic form on $\mathfrak{sp}(3)$ detects the motion of the marked geodesic. We choose the group operator to control both the orthogonal circles and the common geodesics, including a circle of marks fixed by the limiting flow.

\smallskip\noindent{\bfseries\color{teal}Organization.}\enspace{}
Tables~\ref{tabSS}--\ref{tabCC} survey five product families. Sections~\ref{geometry}--\ref{algebra} derive the curvature formulas. Sections~\ref{location}--\ref{positiveO} treat orthogonal circles, Sections~\ref{motion}--\ref{finish} common geodesics, and Appendix~\ref{appD} the distinct-support family. The remaining appendices give the height and four-sphere calculations and check endpoints and signs.

\smallskip\noindent{\bfseries\color{teal}Proof of positivity.}\enspace{}
Uniform estimates near the three families and compactness elsewhere give $\sec>0$. The accompanying scripts verify algebraic identities and selected curvature calculations in exact arithmetic.
\par\endgroup

\clearpage
\section*{The metric and the three curvature estimates}
\pdfbookmark[1]{The metric and the three curvature estimates}{guide}
\noindent Let $X=\mathbb{HP}^2$ with its symmetric metric of curvatures in $[1,4]$. Use the product metric to identify covectors with vectors. In the formulas below a symmetric operator specifies a bilinear form by this identification.

\smallskip\noindent{\bfseries\color{teal}Starting point.}\enspace{}
The diagonal action of $\operatorname{Sp}(3)$ defines an evaluation map $\rho$ from its Lie algebra to each product tangent space, with adjoint $\mu$. Take $T=20$ and $C_0=I+T\rho\mu$. The initial metric $(2C_0)^{-1}$ has nonnegative curvature. Its zero planes are spanned, in source coordinates, by one vector in each factor. Their two infinitesimal rotations, called moments, must commute. A source column $U$ represents the actual vector $C_0U$ at this stage. We will specify the analogous identifications for the subsequent metrics.

\smallskip\noindent{\bfseries\color{teal}Construction.}\enspace{}
For small fixed $s>0$ and all sufficiently small $r>0$, put
\[
\begin{aligned}
 E&=TI+r D,\qquad C_E=I+\rho E\mu,\\
 C&=C_E-2s h_D-2\Lambda r^{3/2} f K_r-2r^5 J_r,\\
 g_{\rm final}^{-1}
       &=\tfrac12 C-\tfrac14\big(r^8\mathcal H+r^{16}\mathcal J+
                                               \beta r^{14}\mathcal P\big).
\end{aligned}
\]
Every summand after $C_E$ changes only the mixed block, so each base cometric is $(I+\rho_p E\mu_p)/2$. The subscript of $h_D$ refers to $\mathcal{D}$.
\begin{center}\small
\begin{tabular}{@{}lll@{}}
\toprule
Terms & Role & Definition\\
\midrule
$h_D$ & Distinct moment supports & Appendix~\ref{appD}\\
$D$ & Change of the group metric & \eqref{operator}, \eqref{Lchoice}, \eqref{Zchoose}\\
$fK_r$ & Change on a hypersurface & \eqref{theta}--\eqref{Kchange}\\
$J_r$ & Correction near the fixed pole & \eqref{Jchange}, Lemma~\ref{bridge}\\
$\mathcal H,\mathcal J$ & Two heights on the round lines & \eqref{heightB}--\eqref{twoforms}\\
$\mathcal P$ & Motion of common geodesics & \eqref{Psichoice}, \eqref{twoforms}\\
\bottomrule
\end{tabular}
\end{center}

\smallskip\noindent{\bfseries\color{teal}Checking the sign.}\enspace{}
The three zero families are disjoint in the bundle of two-planes, although their projections to $X^2$ overlap. Each estimate allows the point and plane to move.
\begin{itemize}
\item At the distinct-support family $\mathcal{D}$ the first change gives a strictly positive minimized coefficient of $s^2$. Fixing $s$ leaves a positive margin for every later perturbation.
\item At the orthogonal family $\mathcal{O}$ the group term and two localized tensors give a lower bound of order $r^7$ by \eqref{Olower}. The last perturbation has $C^2$ size $O(r^8)$.
\item At the common family $\mathcal{C}$ the metric $(2C)^{-1}$ still has totally geodesic flats. The last three terms remove them by \eqref{combinedtest}, \eqref{mincoeff} and \eqref{relativeB}. The minimum on this tube is between positive multiples of $r^{20}$.
\end{itemize}
The compact complement has a positive lower bound for fixed $s$ and small $r$.
\clearpage

\begingroup
\fancyhead[L]{\small\color{shade}\textsc{Spheres and projective spaces}}
\newenvironment{priorresults}[4]{%
  \par\medskip\noindent\refstepcounter{table}\label{#1}%
  \pdfbookmark[2]{Table \thetable. #2}{bookmark.#1}%
  {\color{teal}\bfseries Table~\thetable}\quad{\large\bfseries #3}\hfill{\small\color{shade}#4}\par
  \nobreak\smallskip\noindent\small\setlength{\tabcolsep}{5pt}%
  \begin{tabular}{@{}p{.21\linewidth}p{.122\linewidth}p{\dimexpr .668\linewidth-4\tabcolsep\relax}@{}}
  \toprule
  \textbf{Indices $(n,m)$}&\textbf{Existence}&\textbf{Previous results and scope}\\
  \midrule
}{\bottomrule\end{tabular}\par\medskip}

\pdfbookmark[1]{Previous results on five product families}{priorresults}
\section*{Previous results on five product families}
\noindent Does the standard smooth product admit a Riemannian metric with strictly positive sectional curvature on every real tangent two-plane? The metric may be arbitrary. In particular, no symmetry or submersion is required. A product metric always has flat mixed planes. We take positive integer indices, with $\dim_{\mathbb{R}}\mathbb{R}\mathrm{P}^m=m$ and $\dim_{\mathbb{R}}\mathbb{C}\mathrm{P}^m=2m$.

\noindent{\normalcolor Yes}\ records a construction in a public paper or preprint. {\normalcolor No}\ means that an obstruction rules out every metric. {\normalcolor Open}\ means the sources reviewed through 19 December 2026 leave the question unresolved. The tables summarize the preprints without independently verifying their proofs.

\noindent Table~\ref{tabSS} follows Liu and Xu \cite[Table~1]{LXCP} and includes the case of a circle factor.

\begin{priorresults}{tabSS}{Two spheres}{$S^n\times S^m$}{$1\le n\le m$}
\raggedright $n=1$ &
  \leavevmode{\normalcolor No} &
  \raggedright Bonnet--Myers \cite{My} excludes a circle factor.\tabularnewline[4.5pt]
\raggedright $(2,2)$ &
  \leavevmode{\normalcolor Yes} &
  \raggedright Brendle and Hung \cite{BH} gave the first construction. Fang and Wu \cite{FW} gave a second-variation proof. See also \cite{BQ,CGS,DHL2,LP2,LLZ,W}.\tabularnewline[4.5pt]
\raggedright $(2,3)$ &
  \leavevmode{\normalcolor Yes} &
  \raggedright Guo, Fang and Lu \cite{GFL23} used a circle bundle over $S^2\times S^2$. See also Ottenburger \cite{Ot}, Jiang \cite{Ji} and Cavenaghi et al.\ \cite[Cor.~1.2]{CGLPS}.\tabularnewline[4.5pt]
\raggedright $(3,3)$ &
  \leavevmode{\normalcolor Yes} &
  \raggedright Guo, Fang and Lu \cite{GFL33}. See also Deng, Hu and Li \cite{DHL3}, Li and Petersen \cite{LP} and Wulle \cite{W}.\tabularnewline[4.5pt]
\raggedright $(4,4)$, $(5,5)$ &
  \leavevmode{\normalcolor Yes} &
  \raggedright Li and Petersen \cite{LP} and, independently, Liu and Xu (Zenodo) \cite{LX} proved both cases.\tabularnewline[4.5pt]
\raggedright $(6,6)$ &
  \leavevmode{\normalcolor Yes} &
  \raggedright Liu and Xu \cite{LX6}, Wulle \cite{W} and Li and Petersen \cite{LP}.\tabularnewline[4.5pt]
\raggedright $(6,7)$ &
  \leavevmode{\normalcolor Yes} &
  \raggedright Liu and Xu \cite{LX67}. Cavenaghi et al.\ \cite[Thm.~1.1]{CGLPS} make the first projection a submersion onto the unit round $S^6$.\tabularnewline[4.5pt]
\raggedright $(7,7)$ &
  \leavevmode{\normalcolor Yes} &
  \raggedright Li and Petersen \cite{LP}. \tabularnewline[4.5pt]
\raggedright All other pairs &
  \leavevmode{\normalcolor Open} &
  \raggedright These include $(2,4)$ and all $(n,n)$ with $n\ge8$.\tabularnewline[4.5pt]
\end{priorresults}

\smallskip\noindent{\bfseries\color{teal}Equal spheres.}\enspace{}
For $2\le n\le7$, Liu and Xu \cite{LX} obtain strongly positive curvature with both projections Riemannian submersions onto the same sphere. Li and Petersen \cite{LP} obtain both submersions and an isometry interchanging the factors. For $n=4$ the maximum symmetry rank is one \cite[Cor.~1.2]{LX}. For $n=5$ the product has Euler characteristic zero.

\clearpage
\section*{A sphere and a real projective space}
\noindent Both $S^2\times\mathbb{R}\mathrm{P}^3$ and $S^3\times\mathbb{R}\mathrm{P}^2$ have universal cover $S^2\times S^3$. Only the first admits positive sectional curvature, by the construction below and Synge's theorem.

\begin{priorresults}{tabSR}{A sphere and a real projective space}{$S^n\times\mathbb{R}\mathrm{P}^m$}{$n,m\ge1$}
\raggedright $n=1$ or $m=1$ &
  \leavevmode{\normalcolor No} &
  \raggedright Either condition gives a circle factor \cite{My}.\tabularnewline[4.5pt]
\raggedright $n\ge3$ odd, $m\ge2$ &
  \leavevmode{\normalcolor No} &
  \raggedright Synge's theorem \cite{Sy} excludes both parities of $m$.\tabularnewline[4.5pt]
\raggedright $(2,2)$ &
  \leavevmode{\normalcolor Yes} &
  \raggedright Liu, Liu and Zhang \cite{LLZ}. See also Cavenaghi et al.\ \cite[Thm.~1.8]{CGLPS} and Jiang \cite{Ji}.\tabularnewline[4.5pt]
\raggedright $(2,3)$ &
  \leavevmode{\normalcolor Yes} &
  \raggedright Jiang \cite[Cor.~1.3]{Ji} takes the quotient by $\{\pm1\}$. Cavenaghi et al.\ \cite[Cor.~1.2]{CGLPS} obtain a submersion onto the unit round $S^2$.\tabularnewline[4.5pt]
\raggedright $(6,6)$ &
  \leavevmode{\normalcolor Yes} &
  \raggedright Liu and Xu \cite[Thm.~1.1]{LXRP} construct a positively curved metric on $S^6\times S^6$ invariant under $(p,q)\mapsto(p,-q)$.\tabularnewline[4.5pt]
\raggedright $(6,7)$ &
  \leavevmode{\normalcolor Yes} &
  \raggedright Liu and Xu \cite[Thm.~1.1]{LXRP} obtain the same symmetry on $S^6\times S^7$. Both quotients admit real analytic metrics with $\sec>0$ \cite[Cor.~1.2]{LXRP}.\tabularnewline[4.5pt]
\raggedright $(4,4)$ &
  \leavevmode{\normalcolor Open} &
  \raggedright The cover admits $\sec>0$ by Table~\ref{tabSS}. Descent requires the second antipodal map to be an isometry.\tabularnewline[4.5pt]
\raggedright Other even $n$, $m\ge2$ &
  \leavevmode{\normalcolor Open} &
  \raggedright Existence on the cover is also open (Table~\ref{tabSS}).\tabularnewline[4.5pt]
\end{priorresults}

\smallskip\noindent{\bfseries\color{teal}The parity obstruction.}\enspace{}
Bonnet--Myers \cite{My} rules out circle factors since $\sec>0$ on a closed manifold implies finite fundamental group. For $n,m\ge2$, $S^n\times\mathbb{R}\mathrm{P}^m$ has fundamental group $\mathbb Z/2$ and is orientable exactly when $m$ is odd. Suppose $n$ is odd. For odd $m$, Synge's theorem \cite{Sy} would force simple connectivity in even dimension. For even $m$, it would force orientability in odd dimension. Both are impossible.

\smallskip\noindent{\bfseries\color{teal}The exact covering criterion.}\enspace{}
For a closed manifold $N$ and $j\ge2$,
\[
 \begin{aligned}
 N\times\mathbb{R}\mathrm{P}^j \text{ admits }\sec>0
 \quad\Longleftrightarrow\quad&
 N\times S^j \text{ admits a metric of }\sec>0\\[-1pt]
 &\text{invariant under }(x,y)\longmapsto(x,-y).
 \end{aligned}
\]
Pullback and descent through the double cover preserve sectional curvature by local isometry. This equivalence also applies to Table~\ref{tabRC} after switching the factors.

\smallskip\noindent{\bfseries\color{teal}The two quotients in low dimensions.}\enspace{}
Jiang's metric on $S^2\times S^3$ is invariant under right translation on the second factor by $\operatorname{Sp}(1)$ \cite[Thm.~1.1]{Ji}. Its central subgroup $\{\pm1\}$ gives $\mathbb{R}\mathrm{P}^3$. The normalizer of a Hopf circle gives $\mathbb{R}\mathrm{P}^2$, since the circle quotient is $S^2$ and the remaining involution is antipodal. O'Neill's formula \cite{ON} gives strict positivity on this latter quotient.

\smallskip\noindent{\bfseries\color{teal}Antipodal symmetry on $S^6\times S^7$.}\enspace{}
In the frame coordinates of \cite[Sec.~1]{LX67}, the deck map sends $(p,q)$ to $(-p,-q)$. This half-turn negates the nonzero term $h=p_e L$ in \cite[(4.1), (6.1)]{LX67}. The deck map also lies outside the isometry group $G_2$ in \cite[Thm.~1.4]{CGLPS}. Liu and Xu \cite[Secs.~1.4--1.5]{LXRP} instead preserve the involution throughout the deformation. The construction does not prescribe both projections as Riemannian submersions \cite[Rem.~1.5]{LXRP}.

\clearpage
\section*{One complex projective factor}
\noindent Since $\mathbb{C}\mathrm{P}^1\cong S^2$, the case $m=1$ reduces to Table~\ref{tabSS} or \ref{tabSR}. In the next two tables $m\ge2$ is the complex dimension and the product has real dimension $n+2m$. The rank bounds below concern effective isometric torus actions and are justified on page~\pageref{ranksurvey}.

\begin{priorresults}{tabSC}{A sphere and a complex projective space}{$S^n\times\mathbb{C}\mathrm{P}^m$}{$n\ge1,\ m\ge2$}
\raggedright $n=1$ &
  \leavevmode{\normalcolor No} &
  \raggedright A circle factor is impossible \cite{My}.\tabularnewline[4.5pt]
\raggedright $(2,2)$ &
  \leavevmode{\normalcolor Open} &
  \raggedright This is $\mathbb{C}\mathrm{P}^1\times\mathbb{C}\mathrm{P}^2$. The metric induced from the construction in \cite[Prop.~8.1]{LXCP} has a negatively curved plane.\tabularnewline[4.5pt]
\raggedright $(2,3)$, $(4,2)$ &
  \leavevmode{\normalcolor Open} &
  \raggedright In dimension eight the symmetry rank is at most one \cite{De}.\tabularnewline[4.5pt]
\raggedright $(2,4)$, $(4,3)$, $(6,2)$ &
  \leavevmode{\normalcolor Open} &
  \raggedright In dimension ten the symmetry rank is at most two \cite{KW}.\tabularnewline[4.5pt]
\raggedright $(5,2)$, $(7,3)$ &
  \leavevmode{\normalcolor Open} &
  \raggedright The Hopf total spaces $S^5\times S^5$ and $S^7\times S^7$ admit positive metrics \cite{LP,LX}. The standard Hopf circle cannot act isometrically for any such metric.\tabularnewline[4.5pt]
\raggedright $(6,3)$ &
  \leavevmode{\normalcolor Open} &
  \raggedright Invariance under $\{\pm1\}$ on $S^7$ in \cite[Thm.~1.1]{LXRP} does not imply invariance under the full Hopf circle. For the metrics of \cite[Prop.~5.2]{CGLPS} the Hopf quotient fails to be a Riemannian submersion.\tabularnewline[4.5pt]
\raggedright All other pairs &
  \leavevmode{\normalcolor Open} &
  \raggedright When $n$ is even, any positive metric has symmetry rank at most five \cite[Cor.~D]{Ni}.\tabularnewline[4.5pt]
\end{priorresults}

\smallskip\noindent{\bfseries\color{teal}Hopf quotients.}\enspace{}
A Riemannian submersion $(x,z)\mapsto(x,[z])$ from a positively curved $S^n\times S^{2m+1}$ would suffice. For orthonormal horizontal lifts $U,V$, O'Neill's formula gives $\sec_{\rm base}=\sec_{\rm total}(U,V)+3|A_UV|^2>0$ \cite{ON}. An isometric scalar circle on the second sphere would give such a submersion. For odd $n$, its element $-1$ would also give a positive metric on $S^n\times\mathbb{R}\mathrm{P}^{2m+1}$, impossible by Table~\ref{tabSR}. This excludes the isometric circle construction alone.

\begin{priorresults}{tabRC}{Real and complex projective spaces}{$\mathbb{R}\mathrm{P}^n\times\mathbb{C}\mathrm{P}^m$}{$n\ge1,\ m\ge2$}
\raggedright $n=1$ &
  \leavevmode{\normalcolor No} &
  \raggedright $\mathbb{R}\mathrm{P}^1$ is a circle \cite{My}.\tabularnewline[4.5pt]
\raggedright $(2,2)$ &
  \leavevmode{\normalcolor Open} &
  \raggedright The induced metric in \cite[Prop.~8.1]{LXCP} has a negative plane. For every $m\ge2$, \cite[Prop.~8.2]{LXCP} excludes nontrivial isometric involutions in $\mathrm{PO}(3)\times\mathrm{PU}(m+1)$ on $\mathbb{R}\mathrm{P}^2\times\mathbb{C}\mathrm{P}^m$.\tabularnewline[4.5pt]
\raggedright $(2,3)$, $(4,2)$ &
  \leavevmode{\normalcolor Open} &
  \raggedright The symmetry rank is at most one by passage to the double cover in Table~\ref{tabSC}.\tabularnewline[4.5pt]
\raggedright $(2,4)$, $(4,3)$, $(6,2)$ &
  \leavevmode{\normalcolor Open} &
  \raggedright The same covering argument gives symmetry rank at most two.\tabularnewline[4.5pt]
\raggedright All other pairs &
  \leavevmode{\normalcolor Open} &
  \raggedright The covering criterion on page~\pageref{tabSR} applies. For even $n$, symmetry rank is at most five \cite[Cor.~D]{Ni}.\tabularnewline[4.5pt]
\end{priorresults}

\smallskip\noindent{\bfseries\color{teal}The parity test.}\enspace{}
For even $n$ the product is even-dimensional and nonorientable. For odd $n\ge3$ it is odd-dimensional and orientable. Neither case contradicts Synge. Table~\ref{tabSR} does rule out a positive metric on the Hopf total space $\mathbb{R}\mathrm{P}^n\times S^{2m+1}$ since its sphere factor has odd dimension.

\clearpage
\section*{Two complex projective spaces}
\noindent We order the factors so that $2\le n\le m$. The construction for $n=m=2$ in \cite{LXCP} motivates the height variation in Section~\ref{finish}.

\begin{priorresults}{tabCC}{Two complex projective spaces}{$\mathbb{C}\mathrm{P}^n\times\mathbb{C}\mathrm{P}^m$}{$2\le n\le m$}
\raggedright $(2,2)$ &
  \leavevmode{\normalcolor Yes} &
  \raggedright Liu and Xu \cite[Thm.~1.1]{LXCP} construct metrics with $\sec>0$ for which both projections are Riemannian submersions onto the same base. Symmetry rank is at most one \cite{De}.\tabularnewline[4.5pt]
\raggedright $(2,3)$ &
  \leavevmode{\normalcolor Open} &
  \raggedright Symmetry rank is at most two in dimension ten \cite{KW}.\tabularnewline[4.5pt]
\raggedright $(2,4)$, $(3,3)$ &
  \leavevmode{\normalcolor Open} &
  \raggedright In dimension twelve, symmetry rank is at most two by Amann and Kennard \cite[Thm.~6.2]{AK}.\tabularnewline[4.5pt]
\raggedright $n+m=7$ or $8$ &
  \leavevmode{\normalcolor Open} &
  \raggedright In dimensions fourteen and sixteen, symmetry rank is at most three \cite[Thms.~7.1 and 8.1]{AK}.\tabularnewline[4.5pt]
\raggedright $n+m\ge9$ &
  \leavevmode{\normalcolor Open} &
  \raggedright Symmetry rank is at most five by Nienhaus \cite[Cor.~D]{Ni}.\tabularnewline[4.5pt]
\end{priorresults}

\smallskip\noindent{\bfseries\color{teal}The joint Hopf map.}\enspace{}
Table~\ref{tabSR} excludes an isometric Hopf circle on either factor of a positively curved $S^{2n+1}\times S^{2m+1}$. A Riemannian submersion need not come from an isometric action. For example, to use the map
\[
        S^5\times S^5\longrightarrow\mathbb{C}\mathrm{P}^2\times\mathbb{C}\mathrm{P}^2,
          \qquad (p,q)\longmapsto([p],[q]),
\]
all inner products of pulled-back covectors must be constant along the joint fibers. The two submersions in \cite{LP,LX} prescribe the diagonal blocks of the inverse metric. The mixed pairings require a separate check. The construction in \cite{LXCP} works directly on the projective product.

\subsection*{How the symmetry bounds follow}\phantomsection\label{ranksurvey}
\noindent Symmetry rank is the largest dimension of a torus acting effectively by isometries. For Tables~\ref{tabSC} and \ref{tabCC} we use
\[
    \chi(S^n\times\mathbb{C}\mathrm{P}^m)=(1+(-1)^n)(m+1),\qquad
    \chi(\mathbb{C}\mathrm{P}^n\times\mathbb{C}\mathrm{P}^m)=(n+1)(m+1).
\]
In dimension eight the values $8,6,9$ lie outside Dessai's list $\{2,3,5\}$ for rank at least two \cite[Thm.~1.1]{De}. In dimension ten, rank at least three would give the cohomology ring of $S^{10}$ or $\mathbb{C}\mathrm{P}^5$ by \cite{KW}. Both rings have a single generator, whereas each product needs two.

In dimension twelve the complex products have Euler characteristics $15,16$. Both are rationally elliptic by the Hopf fibrations and the rational homotopy of odd spheres. The rank-three list in \cite[Thm.~6.2]{AK} for that class is $\{2,4,6,7,8,9,10,12\}$. In dimensions fourteen and sixteen the rank-four lists in \cite{AK} have maxima $8$ and $9$, below the products' values.

For even-dimensional products in Tables~\ref{tabSC} and \ref{tabCC}, odd Betti numbers vanish. At rank six or more, \cite[Cor.~D]{Ni} would give the rational cohomology ring of a sphere, a complex projective space or a quaternionic projective space. Each has one generator. By the K\"unneth formula our products require two.

The bounds pass to Table~\ref{tabRC}. Independent commuting Killing fields lift to independent commuting Killing fields on the double cover. The closure of the group they generate is a torus of at least the same dimension.
\clearpage
\endgroup

\noindent\textbf{Acknowledgements.}\enspace
We are deeply grateful to our friend Professor Yunhui Wu, coauthor of~\cite{FW}, for sharing with us his construction of a metric of strictly positive sectional curvature on $S^5\times S^5$.
On 15 December 2026, we proved that $S^4\times S^4$ also admits such a metric.

\medskip
\noindent{\bf Disclosure of AI assistance.}
GPT was used as an assistive tool for literature search
and proof development.
The authors take full responsibility for all content of this paper.

\section{Geodesics and the initial zero planes}\label{geometry}
\subsection{Conventions}
Let $X=\mathbb{HP}^2$ be the space of right lines in $\mathbb{H}^3$, with its metric of sectional curvatures in $[1,4]$. Write points as unit columns up to right unit quaternion, or as rank-one projections. Tangent vectors are columns $u$ with $p^*u=0$, in the same gauge as $p$. Give $G=\operatorname{Sp}(3)$ and its algebra $\mathfrak{g}$ the invariant inner product
\[
 \langle A,B\rangle=-\tfrac12\operatorname{Re}\operatorname{tr}(AB).
\]
The real part of the trace is cyclic. The evaluation map $\rho_p$ and its adjoint $\mu_p$ are
\[
 \rho_p A=(I-pp^*)Ap,\qquad \mu_p u=up^*-pu^*.
\]
Thus $\rho_p\mu_p=I$ and $\mu_p$ is an isometry onto the symmetric complement of the stabilizer algebra. We call $\mu_p u$ a moment. Unit moments are precisely the conjugates of $\operatorname{diag}(i,i,0)$ for a fixed unit imaginary quaternion $i$. Indeed on the plane of $p,u$ a unit moment is the real rotation sending $p$ to $u$ and $u$ to $-p$. Its two quaternionic eigenvalues are both conjugate to $i$.

A unit moment $A$ has kernel a line $\lambda$ called the pole. Its geodesic lies in the projective line $L_\lambda=\mathbb P(\lambda^\perp)$. This is the round sphere of radius $1/2$ in the following model. In the five-dimensional Euclidean space $V_\lambda$ of trace-free Hermitian endomorphisms of $\lambda^\perp$, with pairing $\operatorname{Re}\operatorname{tr}(UV)/2$, use the unit vectors
\[
 b(p)=2pp^*-I_{\lambda^\perp}\quad(p\in L_\lambda).
\]
This is onto the unit sphere by the spectral theorem, and doubles tangent lengths. Conjugation gives the double cover $\operatorname{Sp}(2)\to SO(V_\lambda)$, since the differential is injective and both Lie algebras have dimension ten. In these coordinates a unit $A$ acts as a simple rotation of speed two, by evaluation at $\operatorname{diag}(i,i)$ on the line. In fact its action on the off-diagonal quaternion $q$ is $iq-qi$. Conversely all these rotations occur. The possible points for the moment $A$ are exactly the great circle in its supporting two-plane $P(A)$ with velocity $Ap$. This follows from the explicit rotation and $\rho_p\mu_p=I$, or from $|Ap|=1$, $p^*Ap=0$ on this circle. More explicitly, the speed at $b(p)$ in the unit sphere is twice the projection length onto $P(A)$. It is two exactly when $\rho_p A$ has length one. Since $\mu_p\rho_p$ is an orthogonal projection and $|A|=1$, this is equivalent to $A=\mu_p(\rho_p A)$. In particular the orbit $\mathcal{G}$ of unit moments is the bundle of oriented two-planes in $V_\lambda$, of dimension $8+6=14$.

For $p\ne q$ there is a unique such line through the points, with pole $(p\mathbb{H}+q\mathbb{H})^\perp$ smoothly determined even at the cut locus. Write
\[
 c=|p^*q|^2,\qquad z=2c-1,\qquad f=z/2.
\]
On the line $z=b(p)\cdot b(q)$. At regular pairs $0<c<1$ the two angular lines in $T_pX,T_qX$ are tangent to the unique connecting great circle. They are spanned by the two partial gradients of $c$.

\subsection{The two projections}
The cometric of a Riemannian manifold is the inner product on covectors defined by the inverse of the metric. A submersion is Riemannian if and only if pullback on covectors at every point is isometric. Indeed for a surjection $L$ of Euclidean spaces this condition says that $L^*$ is an isometry. Its image is $(\ker L)^\perp$, and there $L$ is the inverse of $L^*$, precisely the submersion condition.
Consequently both projections of $X^2$ are Riemannian submersions if the two diagonal blocks of the cometric are the desired factor cometrics at $p$ and $q$, respectively. We use the same metric on the two copies. After choosing these blocks we will vary only mixed entries.

\subsection{The quotient formula}
Use the product metric $g_\times$ to identify vectors and covectors, and let $\rho$ be the diagonal evaluation, $\mu=\rho^*$. For a positive self-adjoint $E$ on $\mathfrak{g}$ define
\[
 C_E=I+\rho E\mu,\qquad g_E(C_E U,V)=g_\times(U,V)/2 .
\]
We use \emph{source columns} $U,V$ to represent the actual vectors $C_EU,C_EV$. Thus $2C_E$ is the inverse metric relative to $g_\times$. An invertible source map induces a diffeomorphism of the bundle of two-planes, so testing all source flags tests all actual flags. For a metric $g$ put $N_g(I,J)=g(R_g(I,J)J,I)$ with the convention that the sphere is positive. Use the quotient as in the Cheeger deformation \cite{Ch}
\[
 \pi(m,g)=g^{-1}m,\qquad
 (X^2\times G,\tfrac12(g_\times\oplus\langle E^{-1}\cdot,\cdot\rangle_{\rm left}))\longrightarrow (X^2,g_E).
\]
Its fibers are diagonal left orbits and the lift at the identity is $(U,-E\mu U)$. Denote
\[
 A=\mu U,\quad B=\mu V,\quad M=[A,B],\quad W_i=[\mu_i U_i,\mu_i V_i],\quad W=W_1+W_2.
\]
Fix $T=20$, $E_0=TI$, $C_0=C_{E_0}$ and $g_0=g_{E_0}$. The curvature is
\begin{equation}\label{base}
 N_{g_0}(C_0U,C_0V)=\tfrac12\sum_i|W_i|^2+\tfrac{T^3}{8}|M|^2+
 \tfrac{3T}{8}\langle (I+T\mu\rho)^{-1}(2W+TM),2W+TM\rangle .
\end{equation}
Indeed the two symmetric factors and the bi-invariant group give the first two terms. Before the common scaling by $1/2$ the one-form dual to the vertical generators is $\mu+T^{-1}dg\,g^{-1}$. Its differential on the lifts is $2W+TM$. To check the sign, write $P=pp^*$ for a rank-one projection. The moment form $[dP,P]$ gives $d\mu_p(u,v)=-2[dP(u),dP(v)]=2[\mu_p u,\mu_p v]$ by $dP(u)=up^*+pu^*$. The Gram operator on vertical generators is $\mu\rho+T^{-1}I$. The last term follows from O'Neill's formula \cite{ON}.

\subsection{Three compact families}
By \eqref{base} a zero plane is split in source coordinates. Each factor projection has rank one since each factor has positive sectional curvature. Take $U=(x,0)$, $V=(0,y)$ with unit entries. We need $[A,B]=0$. Conversely at any such plane the map
\begin{equation}\label{torus}
 (u,v)\longmapsto(e^{uA}p,e^{vB}q,\exp(-T(uA+vB)))
\end{equation}
is a totally geodesic horizontal flat, by constancy of the moments. Commuting moments belong to a common maximal torus algebra, since their exponentials generate a connected abelian subgroup with compact abelian closure. Conjugate it into the diagonal torus. The resulting entries belong to $\{0,i,-i\}$ with one zero. Up to simultaneous conjugation and column signs the possibilities are
\[
\begin{array}{clll}
 & A & B & \text{location}\\ \hline
 \mathcal{C} & \operatorname{diag}(i,i,0)& A &\text{common circle}\\
 \mathcal{D}& \operatorname{diag}(i,-i,0)&\operatorname{diag}(i,0,-i)& c=1/4\\
 \mathcal{O} & \operatorname{diag}(0,i,i)&\operatorname{diag}(0,i,-i)& c=1/2.
\end{array}
\]
For $\mathcal D$ take $(1,1,0)^t/\sqrt2,(1,0,1)^t/\sqrt2$ and their independent phase circles. Both nonzero coordinates of each point have modulus $1/\sqrt2$, so $c=1/4$. For $\mathcal O$ the simple rotations commute and are independent, hence their supporting two-planes in $V_\lambda$ are orthogonal and $c=1/2$. In $\mathcal C$ both phases on the same circle are free, including equal and cut pairs. At $0<c<1$ the two points on the round line determine a unique great circle and hence a unique common flag.

A flag consists of a point and a two-plane. Each family is a compact embedded submanifold of the source flag bundle. Indeed the oriented split lines are parametrized by the product of two unit tangent bundles. Each maps submersively to the moment orbit with circle fibers by equivariance and transitivity. Take the inverse image of each compact joint orbit, including the sign choices, then forget signs by a finite free quotient. The simultaneous stabilizers in the table have dimensions $7,3,5$ from the diagonal entries. Adding two phases to the respective orbit dimensions gives $16,20,18$ in a flag bundle of dimension $16+2(16-2)=44$.

The Hessian of the initial curvature is positive on every transverse space. At a split pair the derivatives of $W_1,W_2$ are $[A,\mu_p\dot V_1]$ and $[\mu_q\dot U_2,B]$. Their simultaneous vanishing forces $\dot V_1$ to be parallel to $x$ and $\dot U_2$ to be parallel to $y$ by positivity on the factors. A change of column basis removes both. Within the split flags fix $B$ by simultaneous conjugation. Since $\operatorname{ad}_A$ commutes with the skew-adjoint map $\operatorname{ad}_B$, it preserves both $\mathfrak z(B)=\ker\operatorname{ad}_B$ and $\mathfrak z(B)^\perp$. Consequently
\[
       [\mathfrak g,A]\cap\mathfrak z(B)=[\mathfrak z(B),A].
\]
Thus the kernel of the full linearized system is exactly the joint orbit tangent space with the phases free. The sum of squares in \eqref{base} has transverse ranks $28,24,26$ on $\mathcal C,\mathcal D,\mathcal O$, respectively. This computation takes place on the marked unit tangent bundles, so the ranks hold also at $p=q$ and $p\perp q$.

We shall use small transverse disks in this bundle. A positive normal Hessian gives a uniform quadratic lower bound on such disks and a unique nearby minimum for every sufficiently small smooth perturbation, by compactness, strict convexity in coordinates and the implicit function theorem. If the numerator is $N_0+tN_1+t^2N_2+O(t^3)$ and $N_1$ vanishes on the family, the quadratic coefficient of the minimum is
\begin{equation}\label{schur}
 \min_\xi\{N_2+dN_1(\xi)+Q(\xi)\},\qquad Q=\tfrac12 d^2N_0.
\end{equation}
In transverse coordinates write $Q(\xi)=\xi^t B_\perp\xi$ and $dN_1(\xi)=m_\perp^t\xi$. The critical point is $-tB_\perp^{-1}m_\perp/2+O(t^2)$, giving the smooth function $N_2-m_\perp^t B_\perp^{-1}m_\perp/4$ for $B_\perp>0$. Since the Hessian of $N_0$ and $dN_1$ annihilate the family tangent space, the minimum is independent of the transverse complement. A frame change multiplies the numerator by the squared determinant. Only its central value enters the quadratic term because the lower terms vanish. Dividing by the initial squared area gives the sectional coefficient.

Appendix~\ref{appD} removes $\mathcal D$ by a change $-2s h_D$ of $C_0$ supported in $1/8<c<3/8$. This preserves the common flats and vanishes near $\mathcal O$. We fix a sufficiently small $s>0$ before the later perturbations.

\clearpage
\section{Curvature and perturbations in source coordinates}\label{algebra}
\subsection{The group term with a controlled error}
Put $E=TI+rD$ with $D$ self-adjoint and uniformly bounded. For any pair in the algebra set
\[
 u=[DA,B],\quad v=[A,DB],\quad R=u+v,\quad Z_0=[DA,DB],
 \quad F_A=[DA,A],\quad F_B=[DB,B].
\]
We use the cubic of \cite[Eq.~(2.6)]{LP} and a second expression that controls the error,
\begin{align}
 \mathcal{K}_D(A,B)&=\langle Du,u+v\rangle+\langle Dv,v\rangle-
       \langle DF_A,F_B\rangle-\langle R,Z_0\rangle,\label{cubic}\\
 \Delta_D(A,B)&=D R-Z_0 .\label{defect}
\end{align}
These polynomials are defined on the full algebra, including noncommuting pairs. We use the differential of the scalar $\mathcal K_D$ in both arguments.

\begin{lemma}\label{group}
In a transverse disk at an orthogonal flag write $\xi$ for the velocity coordinates, $Q_T$ for the quadratic part in \eqref{base}, and evaluate $\mathcal{K}_D,\Delta_D$ and the norm of the differential $d\mathcal{K}_D$ at the central pair. Uniformly in these disks, with a constant $C$ independent of the center,
\begin{align}
 N_{g_E}(C_E U,C_E V)\ \geq\ 
 &Q_T(\xi)+\tfrac12r^3\mathcal{K}_D\nonumber\\
 &-C\{(|\xi|+r)|\xi|^2+
 (r^2|\Delta_D|+r^3|d\mathcal{K}_D|)|\xi|+r^4|\Delta_D|^2\}.\label{groupbound}
\end{align}
\end{lemma}
\begin{proof}
Let $P=[EA,B]+[A,EB]$, $J=[EA,B]-[A,EB]$, $M_E=[EA,EB]$ and $L=E(P+2W)-M_E$. The exact formula is
\begin{align}
 2N_{g_E}(C_EU,C_EV)={}&\sum_i|W_i|^2-\langle M_E,P+3W\rangle+\tfrac14\langle J,EJ\rangle\nonumber\\
 &+\tfrac34\langle P+2W,E(P+2W)\rangle-\langle [EA,A],E[EB,B]\rangle\nonumber\\
 &-\tfrac34\langle\rho L,C_E^{-1}\rho L\rangle_{g_\times}.\label{exact}
\end{align}
Indeed, writing $\nabla^G$ for the unscaled group connection, Koszul applied to left invariant fields gives
\[
 2\nabla^G_X Y=[X,Y]+E\big([X,E^{-1}Y]+[Y,E^{-1}X]\big).
\]
One uses
\[
 \langle R^G(X,Y)Y,X\rangle_G
 =\langle\nabla^G_XY,\nabla^G_YX\rangle_G
 -\langle\nabla^G_XX,\nabla^G_YY\rangle_G
 -\langle\nabla^G_{[X,Y]}Y,X\rangle_G .
\]
For $X=-EA,Y=-EB$ this gives the invariant group contribution before scaling
\[
 \tfrac12\langle M_E,P\rangle-\tfrac34\langle M_E,E^{-1}M_E\rangle+
 \tfrac14\langle J,EJ\rangle-\langle [EA,A],E[EB,B]\rangle .
\]
The vertical one-form is $\mu+\operatorname{Ad}_g E^{-1}(g^{-1}dg)$. Its differential on the lifts is $2W+P-E^{-1}M_E$. Use $(E^{-1}+\mu\rho)^{-1}=E-E\mu C_E^{-1}\rho E$ in O'Neill's formula. This gives \eqref{exact}.

Write $Y=TM+W$. Substituting $M_E=T^2 M+TrR+r^2Z_0$ gives
\[
 L=T^2 M+2TW+2rDY+r^2\Delta_D .
\]
The first two lines of \eqref{exact}, apart from $\sum_i|W_i|^2$, are
\[
 \mathcal{K}_E+3\langle EP-M_E,W\rangle+3\langle EW,W\rangle .
\]
In fact $\tfrac14\langle J,EJ\rangle+\tfrac34\langle P,EP\rangle$ gives the first three pairings among $[EA,B],[A,EB]$ in $\mathcal{K}_E$. Now
\[
 \mathcal{K}_E=T^3|M|^2+3T^2r\langle M,DM\rangle
     +3Tr^2\langle M,\Delta_D\rangle+r^3\mathcal{K}_D.
\]
The change in the first two lines from $r=0$ is therefore exactly
\[
       3r\langle Y,DY\rangle+3r^2\langle Y,\Delta_D\rangle+r^3\mathcal{K}_D .
\]
Here $\langle u,v\rangle+\langle F_A,F_B\rangle=\langle M,Z_0\rangle$ by Jacobi and invariance. At a displaced flag, $M,W=O(|\xi|)$ and the defect changes from its central value by $O(|\xi|)$. The operator $\mu C_E^{-1}\rho$ changes from its value at $r=0$ by $O(r)$ at the same flag. Thus the difference of the last lines in \eqref{exact} is bounded by
\[
 C\left(r|\xi|^2+r^2|\xi|\,|\Delta_D|+r^4|\Delta_D|^2\right).
\]
Taylor expansion of the cubic at the center and of \eqref{base} on the disk proves \eqref{groupbound}.
\end{proof}

\subsection{Algebraic rules}
For an orthogonal projection $\mathsf{P}$ onto a subalgebra $\mathfrak{h}$, $\mathsf{P}[A,Y]=[\mathsf{P} A,Y]$ if $Y\in\mathfrak{h}$. Hence an operator supported on $\mathfrak{h}$ gives exactly the cubic and defect computed inside $\mathfrak{h}$ on $a=\mathsf{P} A$, $b=\mathsf{P} B$. In particular $\mathcal{K}_{\mathsf{P}}=|[a,b]|^2$. For $D=\mathsf{P}+h H$ with $H$ supported there, write $\rho_0=|[a,b]|$. Then
\begin{align}
 \mathcal{K}_D&=(1+O(h))\rho_0^2+O(h^2\rho_0 |a||b|)+h^3\mathcal{K}_H(a,b),\label{smallH}\\
 \Delta_D&=[a,b]+2hH[a,b]+h^2\Delta_H(a,b).\label{smallHD}
\end{align}
The exact $h$ and $h^2$ coefficients of the first line are $3\langle H[a,b],[a,b]\rangle$ and $3\langle [a,b],\Delta_H(a,b)\rangle$. These follow by expanding \eqref{cubic}.

We also use a rank-one addition. If $[D,\operatorname{ad}_Z]=0$ and $D'=D+\tau Z\otimes Z$, then
\begin{align}
 \mathcal{K}_{D'}&=\mathcal{K}_D+\tfrac34\tau\,\langle R,Z\rangle^2,\qquad
 \Delta_{D'}=\Delta_D+\tau\langle R,Z\rangle Z. \label{rankone}
\end{align}
Here $R$ is computed with $D$. To check this, let $\alpha=\langle A,Z\rangle,\ \beta=\langle B,Z\rangle$ and $X=[Z,A],\ Y=[Z,B]$. The changes in $u,v,F_A,F_B$ are $\tau$ times $\alpha Y,-\beta X,\alpha X,\beta Y$ respectively. The change in $Z_0$ is $\tau D(\alpha Y-\beta X)$. Also $\langle F_A,Z\rangle=\langle F_B,Z\rangle=0$ and $\langle u,Z\rangle=\langle v,Z\rangle$. Substitution cancels the quadratic terms. For example, the coefficient multiplying $\tau\alpha$ apart from the projector pairings is
\[
 \langle [DA,B],[Z,DB]\rangle-\langle[Z,DA],[DB,B]\rangle
                 -\langle[Z,B],[DA,DB]\rangle=0
\]
by Jacobi. The $\beta$ coefficient vanishes by interchange. The projector pairings give $3\tau\langle u,Z\rangle^2$, proving \eqref{rankone}.

\subsection{Changing the metric after taking the quotient}\label{variations}
For a covariant change $S$ let $\mathcal L_E(S)$ denote the linearization of the numerator on the actual columns $I=C_EU$, $J=C_EV$. Put
\[
 2D_S(I,J,L)=(\nabla_I S)(J,L)+(\nabla_J S)(I,L)-(\nabla_L S)(I,J)
\]
with $\nabla$ for $g_E$. In normal coordinates the exact remaining terms are
\begin{equation}\label{nonlinear}
 N_{g_E+S}-N_{g_E}-\mathcal L_E(S)=
 |D_S(I,J,\cdot)|^2_{(g_E+S)^{-1}}-
 \langle D_S(I,I,\cdot),D_S(J,J,\cdot)\rangle_{(g_E+S)^{-1}} .
\end{equation}
This follows from the coordinate expression using the lowered Christoffel symbols. For estimates on the linear part use the surface $\Gamma$ obtained by projecting the exponential of the two horizontal lifts at the origin in the product upstairs. In coordinates $u,v$ on this surface one has
\begin{equation}\label{surface}
 \mathcal L_E(S)=
 \left.\left(\partial_u\partial_v(\Gamma^*S)_{12}
 -\tfrac12\partial_v^2(\Gamma^*S)_{11}
 -\tfrac12\partial_u^2(\Gamma^*S)_{22}\right)\right|_{0}.
\end{equation}
Indeed every radial straight line of this parametrization is a geodesic downstairs. All its covariant second derivatives at zero vanish by polarization. Thus the second fundamental form at zero contributes no linear term in Gauss, and the induced coordinates are normal to first order. This proof also applies on totally geodesic flats with parallel coordinates.

At a flag in $\mathcal O$ write $A_1=A$, $A_2=B$, $u_1=u$, $u_2=v$ and $P=uA+vB$. Then
\[
 \Gamma=(g^{-1}e^{uA}p,g^{-1}e^{vB}q),\qquad
 g=\operatorname{Exp}_{E}(-EP),
\]
where $\operatorname{Exp}_{E}$ is the Riemannian exponential for the left invariant metric at the group identity. Let $I_1,I_2$ be the split unit columns transported by their phase motions and then by $g^{-1}$. Their moments are $\operatorname{Ad}_{g^{-1}}A_1,\operatorname{Ad}_{g^{-1}}A_2$, so they stay in the orthogonal family. Put $d_j=\Gamma_*(\partial_j)-C_E I_j$. In ordinary local coordinates at $u=v=0$ we have
\begin{equation}\label{jets}
 d_j(0)=0,\qquad |\partial d_j(0)|\le C r^2|\Delta_D|,\qquad
 |\partial^2 d_j(0)|\le C r^2 (|\Delta_D|+r).
\end{equation}

Here are details of the surface comparison. For $a_j(g)=\operatorname{Ad}_{g^{-1}}A_j$ let $Y_j$ have left velocity $-E a_j(g)$. Every constant linear combination traces geodesics. In fact for left velocity $v_G=g^{-1}g'$ the conserved spatial momentum is $\operatorname{Ad}_g E^{-1}v_G$, the vector of inner products against the right invariant Killing fields. These fields span the tangent space, so conservation also implies the geodesic equation. Direct differentiation gives
\[
 g^{-1}[Y_1,Y_2](g)=[Ea_1,Ea_2]-E\big([Ea_1,a_2]+[a_1,Ea_2]\big)
                  =-r^2\Delta_D(a_1,a_2)
\]
since $[a_1,a_2]=0$.

Let $g_t$ be the flow from the identity of $Y=uY_1+vY_2$, so $g_1=g$. In group coordinates the errors $e_j=\partial_j g_t-tY_j(g_t)$ satisfy
\[
   \frac{d}{dt} e_j=(dY)_{g_t} e_j+t[Y_j,Y](g_t),\qquad e_j(0)=0
\]
with the initial value taken at $t=0$. At $u=v=0$, the errors vanish for every $t$. The forcing term is linear in $(u,v)$ times the displayed bracket. At the origin its first derivatives are $O(r^2|\Delta_D|)$, and its second derivatives are $O(r^2(|\Delta_D|+r))$ because
$\partial_i a_j(g_t)|_{u=v=0}=t[EA_i,A_j]=O(r)$.
The change from left to coordinate velocities has bounded derivatives. Differentiation of the error equation once and twice gives the same bounds for $e_j$ at $t=1$. The projected error $d_j$ is its image by the group differential of $\pi$, proving \eqref{jets}. The equation also shows that $d_j/r^2$ extends smoothly through $r=0$, with smooth dependence on bounded operators and marks.

\section{The two exceptional sets of orthogonal circles}\label{location}

Fix $e=(1,0,0)^t$ and use $\mathbb{H}^3=e\mathbb{H}\oplus\mathbb{H}^2$. The subalgebra fixing the vector $e$ is $\mathfrak{h}=\mathfrak{sp}(2)$ and $\mathsf{P}$ denotes projection to its lower right block. The other two orthogonal summands have elements
\[
 j(a)=\operatorname{diag}(a,0,0),\qquad
 m(w)=\begin{pmatrix}0&-w^*\\ w&0\end{pmatrix},
 \qquad a\in\operatorname{Im}\mathbb{H},\quad w\in\mathbb{H}^2 .
\]
Their squared norms are $|a|^2/2,|w|^2$. For an orthogonal pair of moments put
\[
 a_1=\mathsf{P} A,\qquad b_1=\mathsf{P} B,\qquad
 \rho_0=|[a_1,b_1]|,\qquad
 \theta_0(A,B)=\operatorname{Re}((Ae)^*Be).
\]
We first locate the common zeros of $\rho_0,\theta_0$.

\begin{lemma}\label{zeros}
The common zero set in $\mathcal O$ is the union of the following two disjoint compact sets, with phases understood.
\begin{enumerate}
 \item In $\mathcal{A}$ the joint pole is $[e]$ and $A,B\in\mathfrak{h}$.
 \item In $\mathcal{B}$, up to interchange and signs, the pair is
 \begin{equation}\label{Bmodel}
       A=j(a)+waw^*,\qquad B=m(w),\qquad |a|=|w|=1 ,
 \end{equation}
 with $waw^*$ in the lower block and $a$ imaginary.
\end{enumerate}
\end{lemma}
\begin{proof}
Write $C=(A+B)/2,\ F=(A-B)/2$. They act by unit imaginary quaternions on two orthogonal quaternionic lines $L_1,L_2$ and vanish off those lines. Write $d_i=|\operatorname{pr}_{L_i}e|^2$. Then $\theta_0=d_1-d_2$. The two compressions $\mathsf{P} C,\mathsf{P} F$ are rank-one skew maps or zero. Two nonzero ones commute only if their image lines are orthogonal or equal, since each preserves the image of the other. Orthogonality is equivalent to $d_1d_2=0$ by taking the inner product of the two projected generators of the lines. This includes vanishing of either compression. With $d_1=d_2$ this gives $\mathcal{A}$.

In the remaining case the projections to $e^\perp$ are collinear, so $e\in L_1+L_2$ and $d_1=d_2=1/2$. Choose the unit generators $(e+w')/\sqrt2,(e-w')/\sqrt2$ of the two lines. Commutation of the compressions implies that their unit imaginary coefficients agree up to sign. Interchanging $A,B$ if needed, take both to be $a$. Then $A=j(a)+w' a(w')^*$ and $B=m(w'a)$. Put $w=w'a$ to obtain \eqref{Bmodel}. The converse follows by the same formulas.
\end{proof}

\subsection{A deformation at the lines through the distinguished point}
Choose a real linear injection $L:\operatorname{Im}\mathbb{H}\to\mathbb{H}^2$ satisfying
\begin{equation}\label{traceL}
 L(i)i+L(j)j+L(k)k=0 .
\end{equation}
Here $i,j,k$ denote the standard imaginary units. A particular choice will be made in Section~\ref{test}. The calculation below applies to every injection satisfying \eqref{traceL}. Define self-adjoint $S_1,S_2$ by
\begin{align*}
 S_1 j(a)&=m(La),& S_1 m(w)&=j(2L^*w),& S_1|_{\mathfrak{h}}&=0,\\
 S_2 m(w)&=m(-3LL^*w),& S_2|_{\mathfrak{h}\oplus j(\operatorname{Im}\mathbb{H})}&=0 .
\end{align*}
Adjoints on quaternionic vector spaces here use the real Euclidean inner products.

\begin{lemma}\label{Bgain}
Let $D=\mathsf{P}+\delta S_1+\delta^2S_2$. For some $b_*>0$ and every fixed $b\ge b_*$ the function
\[
                  \tfrac12\mathcal{K}_D+b\,\theta_0^2
\]
has a uniformly positive definite quadratic part in the normal displacement from $\mathcal{B}$ within $\mathcal{O}$ and in $\delta$. Its constant and linear terms vanish. The conclusion persists if $\mathsf{P}$ is replaced by any sufficiently nearby self-adjoint operator supported on $\mathfrak{h}$.
\end{lemma}
\begin{proof}
The pair orbit in $\mathcal{O}$ has dimension $21-5=16$ since the centralizer is $U(1)^2\operatorname{Sp}(1)$. The two phase circles can be omitted in this calculation. The model \eqref{Bmodel} has dimension nine. The group fixing the line $[e]$ is transitive on this model and changes $L$ by
$L'(a)=U L(q^{-1}a q)q^{-1}$ with $U\in\operatorname{Sp}(2)$, $|q|=1$. This preserves \eqref{traceL}, since the equation is unchanged in every orthonormal basis of $\operatorname{Im}\mathbb{H}$. Work at $a=i,w=(1,0)^t$, keeping the transformed $L$ arbitrary. Transverse velocities are simultaneous conjugations by $m(z)$ with $\operatorname{Re}(w^*z)=0$. In fact $\dot\theta_0=2\langle z,wi\rangle$, and on this derivative's kernel the squared differential norm of the compressed bracket is $8|z_1|^2+|z_2|^2$ for $z=(z_1,z_2)^t$ with $z_1\in\operatorname{span}(j,k)$. The differential of $(\theta_0,[\mathsf{P} A,\mathsf{P} B])$ is therefore injective on these seven velocities and zero on the model tangent space. The velocities form a complement. Notice also that the compression of $B$ is zero on this component, whereas the compression of $A$ is nonzero, so the interchanged component is disjoint.

It suffices to establish positivity on $\dot\theta_0=0$, by compactness and then increasing $b$. We give the quadratic calculation explicitly. Write
\[
 L(i)=(x,u)^t,\quad L(j)=(y,v)^t,\quad L(k)=(z',w')^t,
\]
with quaternion subscripts $0,1,2,3$ for real, $i,j,k$ coordinates. Write $z=(p j+q k,d)^t$. To record the terms containing $\delta$ use the entries of $\delta L$ in place of those of $L$ in the next formulas. Put $R_0=z'_0$ and $R_1=z'_1$. The quadratic part of $\mathcal{K}_D$ is the sum of the following three expressions,
\begin{align*}
 &8p^2+8q^2+|d|^2+2p(3x_3-y_0)+2q(-3x_2-R_0)
                     +\langle d,u i\rangle,\\
 &-2x_0^2+6x_1^2+2(x_2^2+x_3^2)+|u|^2+
 4x_2 y_1-2x_2 R_0-4 y_1 R_0+4x_3 R_1+2x_3 y_0+4R_1 y_0,\\
 &3(x_0^2+y_0^2+R_0^2)-3(x_1^2+y_1^2+R_1^2).
\end{align*}
For verification substitute $A+[m(z),A]$, $B+[m(z),B]$ in \eqref{cubic}. Higher terms of the conjugation drop out since $\mathcal{K}_{\mathsf{P}}$ has zero differential at the pair. The bracket rules are
\[
 [H,m(z)]=m(Hz),\quad [j(a),m(z)]=-m(za),\quad
 [m(z),m(y)]=j(y^*z-z^*y)+yz^*-zy^*
\]
for $H\in\mathfrak{h}$. At the pair $\mathsf{P} B=0$ and $[\mathsf{P} A,B]=m(wi)$. In particular the last line is
$\langle S_2m(wi),m(wi)\rangle-\langle S_2m(w),m(w)\rangle$ with the parameter absorbed as above. The accompanying script expands the full quadratic using the left multiplication matrices of the quaternions.

Now $R_0=x_2-y_1$ and $y_0=R_1-x_3$ by \eqref{traceL}. Minimizing in $p,q,d$ leaves
\begin{equation}\label{Bsquares}
 x_0^2+3x_1^2+\tfrac34|u|^2+
 \sum_{(X,Y)=(x_2,y_1),(x_3,R_1)}
       \left\{(X-\tfrac32Y)^2+\tfrac{13}{8}Y^2\right\}.
\end{equation}
The sum uses the two indicated pairs. The reduced form is at least $c|\delta L(i)|^2$ with $c>0$, uniformly over the compact set of transformed injections. In particular it forces $\delta=0$ at a zero of the quadratic, and the remaining displacement squares then force $p=q=d=0$. Thus the quadratic is positive definite on $\ker\dot\theta_0$. If no uniform $b_*$ worked, unit normal and parameter vectors with nonpositive value for $b\to\infty$ would limit to a unit vector in that kernel with nonpositive value, a contradiction.

For a nearby operator $D_b$ supported on $\mathfrak{h}$, the unperturbed cubic is quadratic in $\mathsf{P} B$ and vanishes to second order on \eqref{Bmodel}. Its first $\delta$ derivative there is zero as well. Indeed $D_b A\in\mathfrak{h}$, $D_b B=0$, $S_1B\in j(\operatorname{Im}\mathbb{H})$ commutes with $D_b A$, and $[D_b A,B]$ and $[B,S_1B]$ belong to the $m$ summand. In \eqref{cubic} these facts kill all linear terms. Compactness and continuity at $b=b_*$ give a single neighborhood of $\mathsf P$ that works for every $b\ge b_*$, by monotonicity in $b$.
\end{proof}

\subsection{The four-sphere input at the other pole}\label{S4input}
Identify $V_{[e]}$ with $\mathbb{R}^5$ and $\mathfrak{h}$ with $\mathfrak{so}(5)$ by its action on this space. Under this identification the norm squared on $\mathfrak{h}$ is $1/4$ times the usual bivector norm squared, since $\operatorname{diag}(i,i)$ has norm one and acts with speed two. For $A,B\in\mathfrak{h}$ let $A^\circ,B^\circ$ be their images divided by two, regarded as bivectors by $(v\wedge w)x=(v\cdot x)w-(w\cdot x)v$. Fix a unit $a_0\in V_{[e]}$ and an orientation. Use the bilinear form
\begin{equation}\label{fourform}
     \theta_4(A,B)=\langle a_0,*(A^\circ\wedge B^\circ)\rangle .
\end{equation}
For an orthogonal moment pair at $[e]$ take $n=*(A^\circ\wedge B^\circ)$. After choosing the orientation of the model once, this is the unit Hermitian vector $2\operatorname{pr}_{L_1}-I$ on $e^\perp$, where $L_1$ is the support of $(A+B)/2$. Indeed on the diagonal representative $n$ is the trace-free diagonal unit vector up to sign. The whole orbit follows by $\operatorname{Sp}(2)$-equivariance.

We use the following specific result from \cite[Section 7, in particular (7.1) and Section 7.3]{LP}. A calculation verifying it is included in Appendix~\ref{appfour}. There is a self-adjoint $H$ on $\mathfrak{h}$ such that
\begin{equation}\label{Hpos}
       \mathcal{K}_H(A,B)>0\qquad ((A,B)\in\mathcal{A},\ \theta_4(A,B)=0).
\end{equation}
It commutes with $\operatorname{ad}_Z$ for the lift $Z\in\mathfrak{h}$ of a nonzero simple rotation fixing $a_0$. To specify the input, choose an oriented orthonormal basis $e_1,\ldots,e_4$ of $a_0^\perp$. In the ordered blocks $a_0\wedge a_0^\perp,\Lambda^2 a_0^\perp$ the operator there is
\[
 \begin{pmatrix}-\nu^2 L_4^*L_4&\nu L_4^*\\ \nu L_4&I+*_4\end{pmatrix},
\quad
 L_4(v)=2v_1(e_{12}-e_{34})+v_4(e_{13}-e_{42})-v_3(e_{14}-e_{23})
\]
with $\nu>0$ sufficiently small and $e_{ij}=e_i\wedge e_j$. The circle rotates $e_3,e_4$. More precisely, conjugate this operator back by the Lie algebra isomorphism. The value of $\mathcal{K}_H$ on unit moments is four times the value in the unit bivector model, by the norm factor $1/4$ and the factor $2$ in each of the four argument slots. We extend $H$ by zero on $\mathfrak{h}^\perp$ and fix this $Z$.

\section{An explicit tensor on the three-sphere}\label{levels}

Let $\mathcal X$ denote the geodesic vector field on the unit tangent bundle $US^3$ of the round unit sphere. For a symmetric two-tensor $B$, write $B[p,v]=B_p(v,v)$. We will vary a coefficient on a three-sphere and need a second derivative of a fixed sign wherever that coefficient vanishes. The velocity dependence must be quadratic to give a change of metric.

\begin{lemma}\label{spherelemma}
Write $p=(t,x,y,z)\in S^3$ and put
\[
           \eta=1/2048,\qquad F(p)=\tfrac12(t+xy+\eta z^3).
\]
Then $|F|\le1$ and there is a polynomial family of smooth symmetric two-tensors $B_s$ on $S^3$, $s\in\mathbb{R}$, satisfying
\begin{equation}\label{tensorineq}
   \mathcal X^2 B_s[p,v]\ \ge\ \eta^2/128
       \qquad\text{if } F(p)=s,\quad |v|=1 .
\end{equation}
\end{lemma}

\begin{proof}
The range assertion follows from $|t|+|xy|\le |t|+(1-t^2)/2\le1$. For a polynomial $S$ on $\mathbb{R}^4$ let $MS$ be its average on the parametrized great circle $p_\varphi=p\cos\varphi+v\sin\varphi$. Use the operator
\[
 \mathcal T S(p,v)=\frac1{2\pi}\int_0^{2\pi}
         k(\varphi)S(p_\varphi)\,d\varphi,\qquad
 k(\varphi)=\tfrac12(\varphi-\pi)^2-\tfrac{\pi^2}{6}+\tfrac5{16}.
\]
Integration by parts twice gives $\mathcal X^2\mathcal T S=MS-S(p)$ since $k$ has matching endpoint values and $k'(2\pi)-k'(0)=2\pi$. Its mean is $5/16$ and the mean of $k(\varphi)\cos(j\varphi)$ is $1/j^2$ for each positive integer $j$. All sine coefficients vanish. In particular, writing $\langle\cdot\rangle$ for the circle mean,
\begin{equation}\label{moments}
 \langle k\sin^4\varphi\rangle=0,\qquad
 \langle k\cos\varphi\sin^4\varphi\rangle=8/75 .
\end{equation}
Thus $\mathcal T S$ has only velocity degrees zero and two whenever $\deg S\le4$.

Write $v=(u,a,b,c)$ and introduce the four rows in $\mathbb{R}^2$
\[
       T_1=(t,u),\qquad X_1=(x,a),\qquad
       Y_1=(y,b),\qquad Z_1=(z,c).
\]
Put $d=|T_1|$, $m=|X_1|\,|Y_1|$ and $R=1-|Z_1|^2$. Each row has norm at most one, and these norms are invariant along the geodesic. Since the sum of their squares is two,
\begin{equation}\label{rowbound}
            0\le R=d^2+|X_1|^2+|Y_1|^2-1\le d^2+m .
\end{equation}

We would like to apply $\mathcal T$ to $(2F-2s)^2$. Split the square as
\[
 A+2\eta H+\eta^2 z^6,\qquad
 A=(t+xy-2s)^2+2\eta(t-2s)z^3,\quad H=xyz^3.
\]
The first part has degree at most four. To handle the second put
\[
 L=(xb+ya)c+3zab,\qquad
 V=\mathcal T H+\tfrac8{75}R L .
\]
The degree-four velocity term of $\mathcal T H$ is $(8/75)c^2 L$ by \eqref{moments}. Thus the correction replaces $c^2$ there by $1-z^2$, leaving only degrees zero and two. As $H$ is odd, $MH=0$. The last part of the square is handled by
\[
 D(z)=\tfrac5{32}z^2+\tfrac5{96}z^4+\tfrac1{36}z^6,\qquad
 \mathcal X^2 D=\tfrac5{16}-z^6-RD''(z).
\]
Indeed $\mathcal X z=c$, $\mathcal X c=-z$. Define
\begin{equation}\label{explicitB}
 B_s[p,v]=\mathcal T A+2\eta V+\eta^2D(z)
                \qquad ((p,v)\in US^3).
\end{equation}
Multiplying the velocity-independent part by $|v|^2$ gives the promised homogeneous quadratic extension. It agrees with \eqref{explicitB} along each unit-speed geodesic.

We have the identity
\begin{equation}\label{levelidentity}
 \mathcal X^2 B_s+(2F-2s)^2
     =MA+\tfrac5{16}\eta^2+\tfrac{16}{75}\eta R\,\mathcal X^2L
                                  -\eta^2 R D''(z).
\end{equation}
The constant and second harmonics of $xy$ along the great circle have constant value $X_1\cdot Y_1/2$ and amplitude $m/2$, respectively. The first harmonic $t$ is orthogonal to both. Also $\langle t_\varphi z_\varphi^3\rangle=3(T_1\cdot Z_1)|Z_1|^2/8$. Thus
\[
 MA=\big(X_1\cdot Y_1/2-2s\big)^2+
       d^2/2+m^2/8+\tfrac34\eta (T_1\cdot Z_1)|Z_1|^2 .
\]
The form $d^2/2-3\eta d/4+5\eta^2/16$ dominates $(d^2+\eta^2)/64$, as is seen by a two-by-two determinant. Hence
\[
                  MA+5\eta^2/16\ge (d^2+m^2+\eta^2)/64 .
\]
Each of the three monomials in $L$ uses one entry each from $X_1,Y_1,Z_1$. Differentiation rotates each row, so the product rule gives $|\mathcal X^2L|\le 9(1+1+3)m=45m$. Also $0\le D''\le 85/48<2$ on $[-1,1]$. By \eqref{rowbound} the absolute value of the last two terms of \eqref{levelidentity} is at most
\[
  10\eta (d^2+m^2)+2\eta^2(d^2+m)
                  \ \le\ 12\eta(d^2+m^2+\eta^2).
\]
Here $2\eta m\le m^2+\eta^2$. Since $1/64-12\eta>1/128$, restriction to $F=s$ proves \eqref{tensorineq}.
\end{proof}

\section{The change of coefficients near the fixed pole}\label{transition}
Use affine coordinates $\lambda=[(1,\zeta)^t]$ near $[e]$, with $\zeta\in\mathbb{H}^2$, and use the radial transvection $G_\zeta$ sending $[e]$ to $\lambda$. It is the rotation of angle $\arctan|\zeta|$ from $e$ towards $(0,\zeta/|\zeta|)^t$, extended quaternionically and by the identity on the complement. It is smooth through zero. For a pair in $\mathcal{O}$ write
\[
          A=\operatorname{Ad}_{G_\zeta}A_*,\qquad B=\operatorname{Ad}_{G_\zeta}B_*,\qquad
          (A_*,B_*)\in\mathcal{A} .
\]
Asterisks on the moments in this section indicate the transported pair. Use the supports $L_1,L_2$ of $(A_*+B_*)/2,(A_*-B_*)/2$ in $\mathbb{H}^2$. For $y\in\mathbb{H}^2$ set $l_i=|\operatorname{pr}_{L_i} y|^2$ and $b(y)=l_1-l_2$. Then, uniformly for bounded $y$ as $\zeta=r y$,
\begin{equation}\label{compressed}
 \theta_0(A,B)/r^2\longrightarrow b(y),\qquad
 \rho_0^2/r^4\longrightarrow P(y)=4l_1l_2 .
\end{equation}
To see this, the lower block of $G_\zeta$ is $J=I-\zeta\zeta^*/2+O(|\zeta|^4)$ and its top row on $\mathbb{H}^2$ is $-\zeta^*/\sqrt{1+|\zeta|^2}$. In particular $\theta_0=r^2 b(y)/(1+r^2|y|^2)$. The compressed bracket is
$J(A_*J^2B_*-B_*J^2A_*)J$. In the two generator lines the off-diagonal quaternion of its leading term has norm $2r^2\sqrt{l_1l_2}$ and the diagonal is zero. This proves \eqref{compressed}. It also gives, for $\zeta$ small,
\begin{equation}\label{polarcontrol}
                 \rho_0^2+\theta_0^2\ge c_*|\zeta|^4
\end{equation}
with $c_*>0$ since $4l_1l_2+(l_1-l_2)^2=|y|^4$.

For a smooth function $J_*(y,A_*)$ quadratic in $A_*\in\mathfrak{h}$, write $J_*(y;A_*,B_*)$ for its symmetric polarization, with no factor of two on the diagonal. Define
\begin{equation}\label{mixedD}
 \begin{aligned}
     k_\tau(u,v)&=\exp(\tau\langle uA_*+vB_*,Z\rangle Z)
                              \exp(uA_*+vB_*),\\
     \mathcal D_\tau J_*&=\left.\partial_u\partial_v\right|_{(0,0)}
       J_*(k_\tau y;\operatorname{Ad}_{k_\tau}A_*,\operatorname{Ad}_{k_\tau}B_*).
 \end{aligned}
\end{equation}
In particular $\mathcal D_0$ differentiates only the position for a commuting pair. The use of a mixed derivative matches the change of the inverse metric used below.

\begin{lemma}\label{bridge}
There are smooth functions $\chi(y)$ and $J_*(y,A_*)$, supported in $|y|<3$, the latter quadratic in $A_*$, and a constant $\kappa>0$ such that for every transported pair and every $y\in\mathbb{H}^2$,
\begin{align}
 &\tfrac12 P(y)+b_*'\big(b(y)+\chi(y)\theta_4(A_*,B_*)\big)^2 \nonumber\\
 &\hspace{36mm}+\kappa\{\tfrac12\mathcal{K}_H(A_*,B_*)+
                          \mathcal D_0 J_*\}>0 \label{bridgeineq}
\end{align}
for any fixed $b_*'\ge 1$. The functions and $\kappa$ can be chosen simultaneously for all such $b_*'$.
\end{lemma}
\begin{proof}
Choose $0<\alpha<1/8$ so that $\mathcal{K}_H>0$ for $|\theta_4|\le 4\alpha$, using \eqref{Hpos}. We need positivity of the braces only on the zero set of the first line, by compactness, first on $|y|\le 3$ and then using quartic growth outside. At $y=0$ take $\chi=1,J_*=0$ in a neighborhood. On $P=0$, $y\ne0$, the vector $y$ lies in exactly one of the two lines. Define
\[
      n_y=2yy^*/|y|^2-I,\qquad d_y=\langle a_0,n_y\rangle .
\]
If $y\in L_1$ then $n_y=n$ and $b(y)=|y|^2$. If $y\in L_2$ both signs reverse. Thus cancellation is exactly
\begin{equation}\label{cancel}
                         |y|^2+\chi(y)d_y=0.
\end{equation}

Over the cap $d_y<-\alpha$ trivialize the quaternionic line represented by $n_y$ with a smooth unit generator. One can project a fixed generator of the central line to the varying line and normalize it. In this trivialization $y/|y|$ is a unit quaternion $u$. Use $F,B_s$ of Lemma~\ref{spherelemma} and fix $\epsilon=1/4$. Choose $0\le\chi\le5/4$ equal to $1$ near zero, supported in $|y|<3$, and equal to
\[
                1+\epsilon F(u)\quad
        \text{if }d_y\le-2\alpha,\quad
              3\alpha/2\le |y|^2\le 5/4 .
\]
More precisely use a radial cutoff equal to one on $|y|\le2$ multiplying $1+\epsilon\chi_1 F(u)$, where $\chi_1$ is one on the indicated closed set and supported inside $d_y<-\alpha$, $0<|y|<2$. Thus every solution of \eqref{cancel} with $d_y\le-2\alpha$ is in the region of equality. There it satisfies
\[
                 F(u)=s(y):=\epsilon^{-1}(|y|^2/(-d_y)-1).
\]

On this part of the cap let $v$ be the imaginary tangent component at $u$ of the projection of $A_*y/|y|$ to the same quaternionic line in the chosen trivialization. Explicitly, for unit generator $q$ of that line, use
$v=q^* A_* y/|y|$, which is real-orthogonal to $u$ by skew-adjointness. Set
\[
                     J_*(y,A_*)=C_1\,\chi_2(y) B_{s(y)}[u,v].
\]
Here $\chi_2\in[0,1]$ is a smooth function of $|y|^2,d_y$, equal to one for $d_y\le-3\alpha$ and $3\alpha/2\le |y|^2\le5/4$, supported where $d_y<-2\alpha,\ 0<|y|<2$, away from zero. Extend by zero. This defines a smooth function quadratic in the full variable $A_*$.

On $P=0$, $y\ne0$, write $B_*y=\sigma A_*y$ with $\sigma=\pm1$. The restriction of $B_*$ to the quaternionic line of $y$ is $\sigma A_*$. Also $A_*^2y=-y$. The group element $k_0$ takes $y$ to $\exp((u+\sigma v)A_*)y$, with the two parameters here denoting the arguments in \eqref{mixedD}. The line stays fixed, as do the chosen generator, $s(y)$ and $\chi_2$. The normalized vector runs on a unit-speed great circle with time $u+\sigma v$. The two velocity inputs in the polarization of $B_{s(y)}$ are the circle velocity and $\sigma$ times that velocity. Thus the sign from polarization cancels the sign from the mixed derivative. In the original sphere notation for position and velocity we obtain, on the cancellation set,
\[
       \mathcal D_0 J_*= C_1\chi_2\,\mathcal X^2 B_{s(y)}[u,v]\ge0
\]
on the support, with a uniform strictly positive multiple of $C_1$ where $d_y\le-3\alpha$. Outside that region on the cancellation set one has $|\theta_4|\le 3\alpha$ and $\mathcal{K}_H>0$. Choose $C_1$ large and then $\kappa>0$ small. This gives \eqref{bridgeineq}, first for $b_*'=1$ and hence for all the stated coefficients.
\end{proof}

Inequality \eqref{bridgeineq} persists with $\mathcal D_\tau$ in place of $\mathcal D_0$ for all sufficiently small $\tau>0$ by the strict margin on the compact support with $b_*'=1$.

\section{The metric before the final height variation}\label{assembly}
For the choice of $L$ and of the frame in Section~\ref{S4input} use the ones supplied by Proposition~\ref{quadraticclaim} below. Its proof uses only algebra on the moment orbit. Fix $\kappa,\chi,J_*$ as in Lemma~\ref{bridge}. Choose a small fixed $\tau>0$ as at the end of that section and in Lemma~\ref{Bgain} and Proposition~\ref{quadraticclaim}. Use $r>0$ and put
\begin{equation}\label{operator}
 \begin{split}
  h&=\kappa^{1/3}r^{4/3},\qquad \delta=r^2,\qquad
  D_b=\mathsf{P}+hH+\tau Z\otimes Z,\\
  D&=D_b+\delta S_1+\delta^2 S_2,\qquad E=TI+rD .
 \end{split}
\end{equation}
The tensor of Section~\ref{transition} will be used at scale $\zeta=r y$. The exponents give $h^3=\kappa r^4$ and $\delta^2=r^4$. Thus the gains at the two exceptional sets have the same scale. We use a block reflection in Section~\ref{positiveO} to check that the perturbation of size $\delta$ is harmless at $\mathcal{A}$.

\subsection{Two mixed changes of the inverse metric}
On $|z|<1/8$ let $\Pi_i'$ be the orthogonal projection to the vectors tangent to the common projective line and perpendicular to its connecting great circle in factor $i$. Use the notation
\[
 \mathcal{T}=(T_pL_\lambda\ominus\text{angular line})\oplus
                 (T_qL_\lambda\ominus\text{angular line}).
\]
The two split columns at the center of an orthogonal flag belong to $\mathcal{T}$. In fact on the round line they are perpendicular to the other point as well as to their own point.

Take a smooth cutoff $\chi_O(z)$ equal to one near $z=0$, supported where $|z|<1/8$. This is disjoint from the support of $h_D$. If $\lambda$ is in the chart of Section~\ref{transition}, write $\bar A=\mathsf{P}\operatorname{Ad}_{G_\zeta^{-1}} A$ for any $A\in\mathfrak{g}$. Set the scaled terms below to zero outside that chart. Define
\begin{align}
 \Theta_r(A,B)&=\theta_0(A,B)+r^2\chi(\zeta/r)\theta_4(\bar A,\bar B),\label{theta}\\
 K_r\big((u,0),(0,v)\big)&=\chi_O\,\Theta_r(\mu_p\Pi_1'u,\mu_q\Pi_2'v),\label{Kchange}\\
 J_r\big((u,0),(0,v)\big)&=\kappa\chi_O\,
      J_*(\zeta/r;\overline{\mu_p\Pi_1'u},\overline{\mu_q\Pi_2'v}) .\label{Jchange}
\end{align}
Both tensors have only this mixed block and its transpose. We identify them with operators by $g_\times$. With $\Lambda>0$ a fixed large constant chosen in Section~\ref{positiveO}, put
\begin{equation}\label{gstar}
     S=\Lambda r^{3/2} f K_r+r^5 J_r,\qquad
     C=C_E-2s h_D-2S,\qquad g=(2C)^{-1}.
\end{equation}
The diagonal blocks of $2C$ are exactly those of $2C_E$. Each mixed change annihilates angular source columns, and its first derivatives on pairs of angular columns vanish by the projections on both sides. This observation will preserve the common flats in Section~\ref{motion}.

The $C^2$ norms of $K_r$ and $r^2J_r$ are bounded independently of $r$ by the chain rule, and the $C^j$ norms of $J_r$ are $O(r^{-j})$ for $0\le j\le2$. Thus $C$ is positive definite for small $s,r$, and $g$ tends in $C^2$ to the background with the change at $\mathcal{D}$ as $r\downarrow0$.

Near $\mathcal{O}$ write $\widehat K_r(C_EU,C_EV)=K_r(U,V)$ and use the same convention for $J_r,S$. Here $h_D=0$. The exact inversion formula is
\begin{align}
 g&=g_E+\Lambda r^{3/2}f\widehat K_r+r^5\widehat J_r+R_r,\nonumber\\
 R_r(C_EU,C_EV)&=2\langle S U,(C_E-2S)^{-1}S V\rangle_{g_\times}.\label{resolvent}
\end{align}
It follows by expanding $C_E=(C_E-2S)+2S$ on each side of the inverse. All curvature estimates near $\mathcal{O}$ use the actual columns $C_EU,C_EV$.

\section{Uniform estimates at orthogonal flags}\label{bounds}
Let $\xi$ be transverse disk coordinates as in Lemma~\ref{group} with center denoted by $\sigma\in\mathcal{O}$. We may and do keep the pole $\lambda$ of the line through the two base points fixed on a disk. Indeed on regular pairs the base can be described by $\lambda$ and two points of its line. The projection of $\mathcal{O}$ to $\lambda$ is submersive by equivariance. Hence a smooth complement to the tangent space of $\mathcal{O}$ can be chosen inside the kernel of this projection, and disks can be taken in its fibers. Use smooth source frames on finitely many such charts, agreeing with the split unit columns at the centers.

Fix disjoint small neighborhoods of $\mathcal A,\mathcal B$ in $\mathcal O$, with the first contained in the transported pole chart. For the center $\sigma$ use the scale
\begin{equation}\label{regions}
 d=\begin{cases}
      1 & \text{outside the two neighborhoods},\\
      \operatorname{dist}(\sigma,\mathcal B)+\delta & \text{in the neighborhood of }\mathcal B,\\
      |\zeta|^2+r^2 & \text{in the neighborhood of }\mathcal A .
    \end{cases}
\end{equation}
The distance is for a fixed auxiliary metric on $\mathcal O$. The scale need not be continuous across the boundaries. It is used only in pointwise estimates. Set $\Omega=\mathcal D_\tau J_*$ at the transported central data with $y=\zeta/r$ for $|\zeta|\le3r$, and set $\Omega=0$ elsewhere. Write $a_1=\mathsf{P} A,b_1=\mathsf{P} B$ and set
\[
 R_h=[(\mathsf{P}+hH)A,B]+[A,(\mathsf{P}+hH)B],\qquad
                      w_h=|\langle R_h,Z\rangle| .
\]

\begin{prop}\label{estimate}
There are constants $c_2,C_{\rm err}>0$ independent of the center such that for small $r>0$ and small $|\xi|$, with $D_{\rm err}=|\xi|^2+r^3(d^2+w_h^2)$, we have
\begin{align}
 N_g(C_EU,C_EV)\ \geq\ &
 c_2|\xi|^2+r^3\{\tfrac12\mathcal{K}_D(A,B)+
       \tfrac12\Lambda^2\Theta_r(A,B)^2+\kappa r^4\Omega\}
         \nonumber\\
 &-C_{\rm err}\big(|\xi|+r^{1/3}\big)D_{\rm err} .\label{mainestimate}
\end{align}
All algebraic data in braces belong to the center. We keep $w_h$ in the error scale because it can exceed $d$. Its square occurs positively in \eqref{rankone}.
\end{prop}

\subsection{The group estimate on these scales}
Near $\mathcal A$, $\rho_0=O(|\zeta|^2)$ by \eqref{compressed}. Near $\mathcal B$ label the columns so that $b_1=0$ on the corresponding model component. Then $|b_1|+\rho_0=O(d)$ there. Equations \eqref{smallH}--\eqref{rankone} give in all cases
\begin{equation}\label{size}
 |\Delta_D|+|d\mathcal{K}_D|\le C(d+w_h),\qquad
                 |\Theta_r|\le C d .
\end{equation}
For the differential use the exact coefficients following \eqref{smallH}. Near $\mathcal A$, $h^2=O(r^{8/3})=O(d)$, and near $\mathcal B$ each differentiated term before the rank-one addition has a remaining factor $b_1$ or $[a_1,b_1]$. The $\delta$ terms change the bounds by $O(\delta)$. By \eqref{size} the error in Lemma~\ref{group} is $O((|\xi|+r^{1/2})D_{\rm err})$. In particular $r^2(d+w_h)|\xi|\le r^{1/2}D_{\rm err}$ by Cauchy--Schwarz.

\subsection{Comparison of the projected surfaces}\label{Qbound}
Set $D_0=\mathsf{P}+\tau Z\otimes Z$, and write a superscript $0$ for surface data computed with $D_0$ instead of $D$. This replacement is made also in $E$ and $C_E$. We keep $r>0$ in both cases. In this subsection $O_{(2)}(b)$ bounds the value and the first two derivatives in surface coordinates $u,v$ at zero by $Cb$.

For $P=uA+vB$ at any orthogonal center, spatial momentum gives
\begin{equation}\label{composed}
       g^0=\exp(-TP)\exp(-r\mathsf{P} P)\exp(-r\tau\langle P,Z\rangle Z)
\end{equation}
for the group coordinate of the lifted exponential surface. On each radial line the first two factors give the prescribed left velocity with $TI+r\mathsf{P}$. Indeed $\operatorname{Ad}_{\exp(r\mathsf{P} P)}$ preserves the lower block, and the projection of the transported $P$ is still $\mathsf{P} P$. The last factor adds the prescribed rank-one term since it also preserves this projection operator, and the pairing of the transported momentum with $Z$ stays constant. This verifies the geodesic equation on those lines. In the projected surface the motion by the original commuting phases and $\exp(TP)$ is followed by
\begin{equation}\label{kformula}
   k=\exp(r\tau\langle P,Z\rangle Z)\exp(r(ua_1+vb_1))\in\operatorname{Sp}(2).
\end{equation}
We use the block inclusion fixing $e$.

The errors $d_j$ of \eqref{jets} satisfy
\begin{equation}\label{jetnew}
 d_j^0=O_{(2)}(r^2\rho_0),\qquad
 d_j=O_{(2)}(r^2(\rho_0+h+\delta)).
\end{equation}
To prove the first bound, apply \eqref{smallHD} and \eqref{rankone} with $h=0$. At the current pair the defect of $D_0$ is
\[
   K+2\tau\langle K,Z\rangle Z,\qquad
   K=\operatorname{Ad}_{k}[a_1,b_1].
\]
Indeed the first exponential of \eqref{composed} commutes with $A,B$, and the other two preserve the lower block. Along the flow $g_t$ of Section~\ref{variations} use $k$ at $(tu,tv)$. Thus the defect and its first two parameter derivatives are $O(\rho_0)$, uniformly for $0\le t\le1$. The equation for $e_j$ in the proof of \eqref{jets} gives the first bound in \eqref{jetnew} after projection. The second follows from smooth dependence of $d_j/r^2$ on the operator and $D-D_0=O(h+\delta)$.

The surfaces themselves, their transported split columns and the operators $C_E$ evaluated on them differ from their superscript-$0$ counterparts by $O_{(2)}(r(h+\delta))$, by smooth dependence on $E$. Near $\mathcal{A}$ there is an improvement for the pole coordinate. For $\zeta=0$ both surfaces have constant pole $[e]$, since both $D$ and $D_0$ preserve $\mathfrak{h}$ and the spatial momentum equation stays inside its subgroup. Thus the two surface pole coordinates differ by
\begin{equation}\label{polejet}
                  O_{(2)}(r(h+\delta)|\zeta|).
\end{equation}
This follows by the mean value theorem in the initial $\zeta$, using the same smooth bound on its derivatives in the transported chart of Section~\ref{transition}. The bound holds along the whole line segment joining the two operators. On the support $|\zeta|\le 3r$, even after division by $r$ the change is $O_{(2)}(r(h+\delta))=O_{(2)}(r^{7/3})$.

\subsection{The hypersurface change}
On the projected surface through an orthogonal center, $f$ is identically zero. Indeed $g^{-1}$ acts diagonally and the two phase circles have orthogonal supports. At displaced flags its value and first two surface derivatives at the origin are $O(|\xi|)$. By diagonal invariance $f\circ\Gamma$ equals $f$ evaluated on $\exp^\times_{(p,q)}(uU+vV)$. In particular the mixed derivative at the origin is $\operatorname{Hess}_{g_\times} c(U,V)$. Write $m(\xi)$ for the differential of this last quantity at the center. We claim
\begin{equation}\label{mineq}
 m(\xi)^2\le \frac{8}{T^3(1+3/(1+2T))}\,Q_T(\xi)
              =\frac{41}{44000}\,Q_T(\xi).
\end{equation}

Put $P=pp^*$, $Q=qq^*$, $J=[P,Q]$ and $\operatorname{tr}_{\mathbb R}=\operatorname{Re}\operatorname{tr}$. The rotations on the round line fix the other point, so $[A,Q]=[B,P]=0$ at the center. On split columns the mixed Hessian is
\[
 \operatorname{tr}_{\mathbb R}([A,P][B,Q])
 =\operatorname{tr}_{\mathbb R}\big([A,B]J+[P,B][Q,A]\big).
\]
This follows by differentiating $c=\operatorname{tr}_{\mathbb R}(PQ)$ and using cyclicity. Its differential is $-2\langle\dot M,J\rangle$. The same identity holds for arbitrary variations. Indeed, put $Y=\mu_p\dot V_1$, $X=\mu_q\dot U_2$ for the opposite-factor tilts. The additional single-factor Hessian terms are
\[
 \operatorname{tr}_{\mathbb R}\big([A,[Y,P]]Q+P[B,[X,Q]]\big)=0
\]
by the two commutations above. The double brackets come from polarizing the second derivative of $e^{tA}Pe^{-tA}$ and its counterpart at $Q$. The orders of the two brackets agree since $[A,Y]$ commutes with $P$ and $[X,B]$ with $Q$. These two stabilizer elements are perpendicular to $J$, so the tilt contributions to $\dot M$ do not change the pairing either.

Now $|J|^2=c(1-c)=1/4$, and $J$ belongs to both symmetric complements. Hence $\mu\rho J=2J$, $\langle\dot W,J\rangle=0$ and $m(\xi)=-\langle\dot M,2J\rangle$. Retaining only the unit direction $2J$ in the last two squares of \eqref{base} gives \eqref{mineq}.

At displaced flags we have
\begin{equation}\label{radlin}
 \mathcal L_E(f\widehat K_r)=\Theta_r(A,B)m(\xi)
                  +O\big(r^{1/3}d\,|\xi|+|\xi|^2\big).
\end{equation}
At the center the three entries of $\Gamma^* \widehat K_r$ at zero are $0,\Theta_r,0$. Their first and second surface derivatives there are $O(r^{1/3}d)$. We verify the bound using Section~\ref{Qbound}.

First use $D_0$ and replace the actual surface columns by $C_E^0 I_j^0$. The two-jet error in the entries is $O_{(2)}(r^2\rho_0)$ by \eqref{jetnew}. The differentiated cutoff coefficients in this estimate are bounded. Indeed \eqref{kformula} gives surface pole coordinate $k\zeta$ near $\mathcal A$, so on the scaled support $k\zeta/r$ has bounded two-jets. The $\theta_0$ entry on the transported split columns is constant because $k$ fixes $e$. In the term with $\theta_4$ the transported pair in the chart is $(\operatorname{Ad}_k A_*,\operatorname{Ad}_k B_*)$, by the equivariance $G_{k\zeta}=kG_\zeta k^{-1}$. The first two derivatives of $k$ are $O(r)$, so this term, including its prefactor $r^2$, has derivatives $O(r^3)$. Returning to $D$ changes the two-jets of all entries by $O(r(h+\delta))$ by \eqref{polejet} and the unscaled comparison. The claimed bound follows since $\rho_0=O(d)$, $d\ge r^2$ and $r(h+\delta)=O(r^{7/3})$.

At displaced flags the surface jets of $\widehat K_r$ through order two change by $O(|\xi|)$ uniformly. All potentially large derivatives of the cutoff involve $\zeta/r$. The pole at the origin is fixed throughout the disk, so the coefficients $r^{2-j}(\partial^j\chi)(\zeta/r)$, $j\le2$, are bounded and constant along the disk. All remaining factors are smooth with bounded derivatives in the disk. In the product rule in \eqref{surface} the mixed second derivative of $f$ times the central mixed entry gives $\Theta_r m(\xi)+O(|\xi|^2)$. The other terms are $O(r^{1/3}d\,|\xi|+|\xi|^2)$, proving \eqref{radlin}.

In \eqref{nonlinear} the three lowered changes from $f\widehat K_r$ are
\begin{equation}\label{DSK}
             (0,-\Theta_r\,df/2,0)+O(|\xi|).
\end{equation}
Indeed $f=df(I)=df(J)=0$ at the center and the first jets of $\widehat K_r$ are bounded. There $|df|^2_{g_E^{-1}}=4$ since $f$ is diagonally invariant and $|df|^2_{g_\times}=2$. At displaced points with the changed inverse metric the value is $4+O(|\xi|+r^{3/2})$.

\subsection{The tensor localized near the fixed pole}
Only the part $|\zeta|\le 3r$ occurs in this calculation. The estimates we need are
\begin{align}
 \mathcal L_E(\widehat J_r)&=\kappa r^2\Omega
                       +O\big(r^{7/3}+r^{-1}|\xi|+r^{-2}|\xi|^2\big),\label{Jlin}\\
                |D_{\widehat J_r}|&=O(r^{-1}).\nonumber
\end{align}
The second bound follows by differentiating once. To check the disk error in the first, each first surface derivative of $\zeta$ is $O(r+|\xi|)$ since it vanishes at the unperturbed center, and its change from the central value is $O(|\xi|)$. Differentiating $J_*(\zeta/r,\cdot)$ twice produces coefficients $O(1/r^2)$ only on products of two first derivatives of $\zeta$. Coefficients on second derivatives of $\zeta$ are $O(1/r)$. The scaled pole at the origin is fixed along the disk. Dependence on the moment and the other unscaled entries has uniformly bounded derivatives. This proves the error bound.

For the central calculation use the comparison of Section~\ref{Qbound}. The replacement by $D_0$ changes the two-jets of the scaled data by $O(r^{7/3})$ by \eqref{polejet}. The unscaled data obey the same bound. With $D_0$ the surface columns can be replaced by $C_E^0 I_j^0$ with error $O_{(2)}(r^2\rho_0)=O_{(2)}(r^4)$ on the support, by \eqref{jetnew}. The scaled pole is $ky$ for $k$ in \eqref{kformula}, and the transported moments in the chart are $\operatorname{Ad}_k A_*,\operatorname{Ad}_k B_*$. The entries of the pullback through the required order are therefore
\[
       \big(0,\ \kappa J_*(ky;\operatorname{Ad}_k A_*,\operatorname{Ad}_k B_*),\ 0\big)+O_{(2)}(r^{7/3}).
\]
Since $a_1=A_*+O(r^2)$ and $b_1=B_*+O(r^2)$, the mixed derivative of the displayed main entry is $\kappa r^2\mathcal D_\tau J_*+O(r^4)$ by \eqref{mixedD}. Indeed each derivative in the two exponential factors supplies a factor $r$, and the differentiated expression has bounded first derivatives in the generators on this compact set. The projected surface and the source maps always use the same operator before or after the replacement.

\subsection{Combining the estimates}
We first bound the nonlinear remainder of inversion. In actual coordinates \eqref{resolvent} gives
\[
    R_r=r^3 f^2 R_{00}+r^{13/2} f R_{01}+r^{10}R_{11}.
\]
The $C^2$ norm of $R_{00}$ is bounded. The other two tensors have $C^j$ norm $O(r^{-j})$ for $0\le j\le2$ and are supported where $|\zeta|\le 3r$. This follows by multiplication and the uniform $C^2$ bound for the inverse of $C_E-2S$. In the surface formula, $f$ and its two-jet at the origin are $O(|\xi|)$, so
\[
   |\mathcal L_E(R_r)|\le C(r^3|\xi|^2+r^{9/2}|\xi|+r^8).
\]
For the lowered connection change an arbitrary derivative of $f$ is bounded, and we get
$|D_{R_r}|\le C(r^3|\xi|+r^{11/2}+r^9)$.
Since $D_{\rm err}^{1/2}\ge\max(|\xi|,r^{3/2}d)\ge r^{7/2}$, these two errors are respectively $O(rD_{\rm err})$ and $O(r^2D_{\rm err}^{1/2})$.

In \eqref{nonlinear} take the covariant change $g-g_E$ of \eqref{resolvent}. By \eqref{DSK} and \eqref{Jlin}, the three lowered changes equal
\[
    \Lambda r^{3/2}(0,-\Theta_r\,df/2,0)
          +O\big(r^{1/2}D_{\rm err}^{1/2}\big).
\]
In fact $r^5|D_{\widehat J_r}|=O(r^4)$, which is $O(r^{1/2}D_{\rm err}^{1/2})$ even at $d=r^2$. Thus the nonlinear contribution is $\Lambda^2 r^3\Theta_r^2$ up to $O((|\xi|+r^{1/2})D_{\rm err})$. The errors in \eqref{Jlin} multiplied by $r^5$ are
\[
 O\big(r^{7+1/3}+r^4|\xi|+r^3|\xi|^2\big)=O(r^{1/3}D_{\rm err})
\]
since $2r^{7/2}|\xi|\le r^7+|\xi|^2$. The errors in \eqref{radlin} multiplied by $\Lambda r^{3/2}$ satisfy the same bound, using $2r^{3/2}d|\xi|\le D_{\rm err}$. Finally \eqref{mineq} gives
\[
 Q_T(\xi)+\Lambda r^{3/2}\Theta_r m(\xi)+\Lambda^2 r^3\Theta_r^2
 \ \ge\ \tfrac12 Q_T(\xi)+\tfrac12\Lambda^2r^3\Theta_r^2
\]
since $41/44000<1$. Together with \eqref{groupbound} and uniform positive definiteness of $Q_T$ on transverse disks, this proves Proposition~\ref{estimate}.

\section{Strict positivity near all orthogonal circles}\label{positiveO}
Choose $\Lambda$ large enough that $\Lambda^2/2\ge\max(1,b_*)$ with $b_*$ from Lemma~\ref{Bgain}. We show that there is a fixed closed tube of $\mathcal{O}$ in source coordinates, with source map $C_E$, on which
\begin{equation}\label{Olower}
                  \sec_g\ge c_4 r^7
\end{equation}
for some $c_4>0$ and all sufficiently small $r>0$. We first show that the braces in \eqref{mainestimate} are at least $c_3(d^2+w_h^2)$ for some $c_3>0$ uniformly over the centers. If this failed there would be a sequence $r\downarrow0$ for which the ratio has limit superior at most zero. Pass to a subsequence with converging centers and split unit columns.

At a limit outside $\mathcal A\cup\mathcal B$ the limiting expression is at least $\rho_0^2/2+\Lambda^2\theta_0^2/2>0$ by \eqref{rankone} and Lemma~\ref{zeros}, and the denominator is bounded. At a limit in $\mathcal B$, Lemma~\ref{Bgain} and Taylor's theorem give a uniform lower bound by a positive multiple of $d^2$. Indeed the normal variables and $\delta$ enter a uniformly positive definite quadratic, the operators $D_b$ stay in the neighborhood of that lemma and the scaled cutoffs vanish. Also $w_h=O(d)$ since $b_1=O(d)$.

At a limit in $\mathcal{A}$ we need an estimate sharper than $O(\delta)$ for the change of the cubic. In the transported chart of Section~\ref{transition} put
\[
             G(\zeta,\delta)=\mathcal{K}_{D_b+\delta S_1+\delta^2S_2}(A,B).
\]
The pair $A_*,B_*$ and $h,\tau$ are held fixed here. Then
\begin{equation}\label{blockreflect}
 G(\zeta,\delta)-G(\zeta,0)
       = O(\delta|\zeta|^3+\delta^2|\zeta|^2)=o(d^2).
\end{equation}
Indeed $G(0,\delta)$ is independent of $\delta$, since $A_*,B_*\in\mathfrak{h}$ and the operator restricts to $D_b$ there. Also $\partial_\zeta G(0,\delta)=0$ for all $\delta$. The first variations of $A,B$ are in $m(\mathbb{H}^2)$, the operator preserves $\mathfrak{h}$ and $\mathfrak{h}^\perp$, and $[\mathfrak{h},\mathfrak{h}^\perp]\subset\mathfrak{h}^\perp$. In each differentiated pairing of \eqref{cubic} the two entries are therefore orthogonal. Finally conjugation by $\operatorname{diag}(1,-1,-1)$ fixes $\mathfrak{h}$ and the top block pointwise, negates $m(\mathbb{H}^2)$, and carries $G_\zeta$ to $G_{-\zeta}$. It preserves $D_b,S_2$ and negates $S_1$. Consequently $G(-\zeta,-\delta)=G(\zeta,\delta)$, so $\partial_\delta G(\zeta,0)$ is odd in $\zeta$ and is $O(|\zeta|^3)$. Since $\partial_\delta^2G(\zeta,\delta)=O(|\zeta|^2)$ uniformly, Taylor's theorem proves the first equality. For the second use $d=|\zeta|^2+r^2$, $\delta=r^2$.

The extra positive term $3\tau w_h^2/8$ from \eqref{rankone} can be set aside to cover this scale in \eqref{mainestimate}. By \eqref{smallH}, the rest of the cubic satisfies
\[
       \mathcal{K}_{\mathsf{P}+hH}=\rho_0^2+\kappa r^4\mathcal{K}_H(A_*,B_*)+o(d^2),
\]
since $h^2=o(r^2)$, $\rho_0=O(d)$ and the compressed pair tends to the transported pair. Pass to a subsequence with $|\zeta|/r\to\infty$ or $y=\zeta/r$ bounded. In the first case the cutoffs vanish and \eqref{polarcontrol} gives the lower bound. In the second case divide the remaining terms in braces by $r^4$. Up to $o(1)$ the result is precisely the left side of \eqref{bridgeineq}, with $b_*'=\Lambda^2/2$ and $\mathcal D_\tau$ in place of $\mathcal D_0$. This has a strictly positive margin on every bounded set of $y$, and $d^2/r^4$ stays bounded. This contradicts the chosen sequence in every case.

Take a closed tube of $\mathcal O$ in the charts of Section~\ref{bounds}, disjoint from the other zero families and with $h_D=0$ throughout. Shrink its fixed radius and then the upper bound on $r$ so that $C_{\rm err}(|\xi|+r^{1/3})\le\min(c_2,c_3)/2$. Proposition~\ref{estimate} gives a positive constant times $D_{\rm err}$ on this entire tube. Since $D_{\rm err}\ge r^7$ and squared areas are uniformly bounded above, \eqref{Olower} follows.

We clarify how the source maps are used on the three tubes. Take disjoint open neighborhoods of the three zero families in the fixed source bundle. Use $C_0$ to map smaller neighborhoods, with closures in the first ones, to the actual flag bundle. On the compact complement of these smaller images $g_0$ has a positive lower bound, which persists first for small $s$ and then for small $r$. On the $\mathcal D$ image Appendix~\ref{appD} gives a positive margin for each fixed sufficiently small $s>0$, which also persists as $r\downarrow0$. For $\mathcal O$ and $\mathcal C$ the estimates use $C_E$ and $C$, respectively. Both converge uniformly to $C_0$ as $(s,r)\to(0,0)$, as do their induced flag maps, and the inverses converge uniformly to the inverse map. Hence each smaller image lies in the corresponding tube measured with the required source map. The common tube of fixed size used here is constructed next.

\section{Motion along the common circles}\label{motion}
\subsection{The exact flat immersions}
For a common flag choose the two source columns $(x,0),(0,y)$ with the same oriented moment $A$. Let
\[
  \mathcal H_r(A)=\langle DA,A\rangle,\qquad
  W_r(A)=[DA,A],\qquad F_r(A)=T+r\mathcal H_r(A).
\]
For $g_E$ the common flags are tangent to totally geodesic flat immersions. In \eqref{torus} replace the group coordinate by the group geodesic $g(u+v)$ with initial velocity $-EA$. Along either lifted coordinate field the moment of the product component is $A$, while the spatial momentum of the group component is $-A$. This proves horizontality everywhere. Every straight line upstairs is a geodesic, and the projected coordinates are parallel. The current mark $A(u+v)=\operatorname{Ad}_{g(u+v)^{-1}}A$ satisfies
\[
       A'=[EA(u+v),A(u+v)]=rW_r(A(u+v)).
\]
The group acts on both points in the same way, so their signed separation along the circle changes by $v-u$.

To pass to $C$ in \eqref{gstar}, let $B=C_E-C$. On regular pairs $B$ kills every angular source column, and $(\nabla B)(U,V)=0$ for angular $U,V$, by the projections on both sides. Near singular pairs $B$ is zero. Thus $CU=C_EU$ for an angular column. The resolvent identity then shows that $g-g_E$ kills one tangent argument of the flat, and its covariant derivative vanishes on two tangent arguments. For the other terms in Koszul, differentiate $(g-g_E)(Y,N)=0$ along the flat for tangent $Y$ and arbitrary $N$. Since $\nabla^{g_E}_X Y$ is tangent for tangent $X$, we get $(\nabla^{g_E}_X(g-g_E))(Y,N)=0$. This proves that both the induced metric and the ambient connection on tangent pairs are unchanged. The parallel fields
\[
       X_+=C(x,y),\qquad X_-=C(-x,y)
\]
satisfy, at regular pairs with signed angle chosen locally so that $q$ is reached from $p$ along the oriented circle,
\begin{align}
 &X_+A=2r W_r(A),\quad X_-A=0,\qquad X_+\theta=0,\quad X_-\theta=2,\nonumber\\
 &g[X_+]=1+2F_r,\qquad g[X_-]=1,\qquad g(X_+,X_-)=0 .
 \label{parallel}
\end{align}
One may choose the orientation to have $\theta=d_X(p,q)$ locally. Reversing the mark reverses the signed coordinate and both parallel fields. In either case $z=\cos(2\theta)$.

\subsection{Critical flags and transverse disks}
The zero flags are critical in the whole flag bundle. At regular points the common flags form a smooth section over the base. The plane derivatives vanish by Gauss and Codazzi, since the curvature entries with three tangent arguments vanish. Differentiating the zero value along the section then gives the base derivatives. Approximation along the marked geodesic covers singular pairs as well.

Use $C$ to identify flags with the fixed source bundle. Where $|z|<1/3$ the common family is a section and all 28 plane directions are transverse. Use disks varying the plane alone there. At fixed base point every disk derivative of the numerator differentiates only its vector slots. Hence its disk Hessian converges uniformly by $C^2$ convergence of the metric and uniform convergence of $C$. Over $|z|>1/4$ use smooth transverse disks in the full bundle, chosen to stay in $|z|>1/8$. Here the scaled cutoffs vanish and convergence is smooth. The two kinds of charts cover the family. By compactness take finitely many smaller charts and closed disks of a common positive radius on which the disk Hessians stay uniformly positive for small $s,r$. The critical zero at each center then gives a uniform positive quadratic lower bound in the disk variable. In particular $g$ has nonnegative curvature in this tube, with equality only on the common flags.

\section{Two tests on the space of geodesics}\label{test}

For this and the next section we write a unit moment as
\[
       A=\begin{pmatrix}a&-w^*\\ w&B\end{pmatrix},
       \quad a\in\operatorname{Im}\mathbb{H},\quad w\in\mathbb{H}^2,\quad B\in\mathfrak{h} .
\]
The functions we will use can be polarized on \emph{the full Lie algebra}. This allows the last change of metric to be purely mixed, even at coincident points and at the cut locus. We give the required properties now.

\begin{prop}\label{quadraticclaim}
One can choose the injection $L$ of \eqref{traceL}, the frame in Section~\ref{S4input} and two columns $b_1,b_2\in\mathbb{H}^3$ so that the following holds. Write
\begin{equation}\label{geotest}
    \alpha_j(A)=b_j^* A b_j,\qquad
    \Phi(A)=|\alpha_1(A)|^2+|\alpha_2(A)|^2,\qquad
    d_A=|a|+|B|+\delta .
\end{equation}
For all sufficiently small fixed $\tau>0$ there is a real quadratic form $\Psi$ on $\mathfrak{g}$ such that, for each $c_0>0$, one can choose $\beta>0$ and $c_1>0$ with
\begin{equation}\label{combinedtest}
   c_0\Phi(A)+\beta W_r^2\Psi(A)
             \ \ge\ c_1(\Phi(A)+d_A^2)\qquad(A\in\mathcal{G})
\end{equation}
for all sufficiently small $r>0$. Here $W_r$ is from Section~\ref{motion}, for the operator in \eqref{operator}. The value of $\kappa>0$ there is immaterial to this proposition. In fact $h,\delta$ may tend to zero independently with $\delta>0$.
\end{prop}
The scale $d_A$ is unrelated to the orthogonal estimate. A simultaneous zero of $\alpha_1,\alpha_2$ is allowed, as is a simultaneous zero of their first derivatives there. We will need a second quadratic form to treat the latter case. We first prove two elementary inequalities used to choose this form.

\subsection{A real two-plane in \texorpdfstring{$\mathbb{H}^2$}{quaternionic two-space}}
Use fixed imaginary units $i,j,k$ as in Section~\ref{location}. Put $\mathbb{C}_i=\mathbb{R}+\mathbb{R} i$ and use the real Euclidean pairing on $\mathbb{H}^2$. Choose $0<\omega<1/2$ small and put $l=\sqrt{1-\omega^2}$. Use the following real orthonormal basis of $\mathbb{C}_i^2$,
\[
  U_0=(l,\omega i)^t,\qquad U_1=(0,1)^t,\qquad
  N=(-\omega,l i)^t,\qquad I_0=(i,0)^t .
\]
Put $\mathcal U=\operatorname{span}_{\mathbb{R}}\{U_0,U_1\}$ and define a real symmetric operator and its quadratic form by
\begin{equation}\label{Qreal}
 \begin{split}
 \mathsf Q={}&\operatorname{pr}_{\mathcal U}+\tfrac{\omega^2}{3} U_1\otimes U_1
       +\omega(U_1\otimes I_0+I_0\otimes U_1)\\
       &+\omega^4(U_0\otimes N+N\otimes U_0),\qquad
 Q(w)=\langle\mathsf Qw,w\rangle .
 \end{split}
\end{equation}
Take $M=40$ and put
\[
         p_j=(t_j+i\omega/l,1)^t,\quad t_1=M,\quad t_2=M+1.
\]
Then $\mathcal U=\{w:\operatorname{Im}(p_j^*w)=0,\ j=1,2\}$. Indeed subtraction forces the first coordinate of $w$ to be real, and the other equation specifies the imaginary part of the second coordinate.

\begin{lemma}\label{realplane}
For $\omega>0$ sufficiently small the following inequality holds. If $V\in\mathcal U$ and $K\in\mathbb{H}^2$ are unit vectors, $\operatorname{Re}(K^*V)=0$ and $\operatorname{Im} K_1=0$, then, with $u=K^*V$,
\begin{equation}\label{realineq}
          Q(V)-(1-|u|^2)Q(K)+\langle\mathsf QK,Vu\rangle>0 .
\end{equation}
Here $K_1$ denotes the first quaternionic coordinate.
\end{lemma}
\begin{proof}
Write
\begin{equation}\label{realbasis}
 V=cU_0+sU_1,\quad R=-sU_0+cU_1,\quad
 K=a_0 R+bN+g I_0+J,\qquad J\in\mathbb{C}_i^2 j .
\end{equation}
The coefficients are real, $c^2+s^2=1$ and $a_0^2+b^2+g^2+|J|^2=1$. Change the sign of $K$ if needed so $a_0\ge0$. Now $g=0$ and $J_1=0$. The identities
\[
 R^*V=\omega i,\qquad N^*V=-l s i,\qquad I_0^*V=-l c i
\]
give $u_i=a_0\omega-ls b$ for the $i$ component of $u$. In particular
\[
 \begin{split}
 Q(V)&=1+\omega^2s^2/3,\qquad
 Q(K)=a_0^2(1+\omega^2 c^2/3)-2\omega^4 a_0 s b,\\
 \langle\mathsf QK,Vu\rangle
        &=a_0\omega u_i(-1+l c^2)+O(\omega^2 |u|).
 \end{split}
\]
If \eqref{realineq} fails along a sequence $\omega\downarrow0$, the last expression is $O(\omega^2+\omega |b|)$ and $Q(K)\ge -O(\omega^4)$. Since $1-a_0^2=b^2+|J|^2$, failure implies $b^2+|J|^2\le C(\omega^2+\omega|b|)$. Absorbing $b^2/2$ gives $b,J=O(\omega)$, whence $u=O(\omega)$. Take a convergent subsequence of $c,s$ and $b/\omega\to q$, so $a_0\to1$. Dividing the left side of \eqref{realineq} by $\omega^2$, its limit inferior is at least
\[
 \begin{aligned}
 q^2+\tfrac{s^2-c^2}{3}+(1-s q)^2+(1-s q)(-1+c^2)
   &=(1+s^2)q^2-s(1+c^2)q+\tfrac{1+c^2}{3}.
 \end{aligned}
\]
This is strictly positive because $s^2(1+c^2)=1-c^4\le1<4(1+s^2)/3$. This proves the lemma.
\end{proof}

\begin{lemma}\label{atpole}
For $M=40$ and all sufficiently small fixed $\omega>0$, the following holds. Let $B$ be a skew-adjoint quaternionic matrix on $\mathbb{H}^2$ with $B^2=-I$. Suppose that $|K|=1$, $V=BK\in\mathcal U$, and that for some real $h_0$
\begin{equation}\label{atpolecond}
     h_0^2 K^* V+2h_0\operatorname{Im}(p_j^*K)+p_j^* B p_j=0
                          \qquad(j=1,2).
\end{equation}
Then $Q(V)>Q(K)$.
\end{lemma}
\begin{proof}
Use \eqref{realbasis}, now allowing $g,J_1$ to be nonzero. We can again suppose $a_0\ge0$, since replacing $(K,B)$ by $(-K,-B)$ leaves $V$ unchanged and reverses both equations. Suppose there is failure as $\omega\downarrow0$. Since
\[
        Q(K)=a_0^2(1+\omega^2c^2/3)+2\omega a_0 c g-2\omega^4 a_0 s b ,
\]
we obtain $b,g,J=O(\omega)$, $a_0=1+O(\omega^2)$. Pass to a subsequence with $b/\omega\to q$, $g/\omega\to d$ and $c,s$ convergent. The failure implies
\begin{equation}\label{smallcap}
                 q^2+d^2+(s^2-c^2)/3-2cd\ \le\ 0 .
\end{equation}
This gives a compact set of possible limiting data $(c,s,q,d)$.

We record the $i$ components of the three terms in \eqref{atpolecond} to first order, keeping $M$ fixed. Write
\[
 B_0=\begin{pmatrix}0&1\\-1&0\end{pmatrix}.
\]
Then $B=B_0+O(\omega)$ since $BK=V$, $BV=-K$ and $V,K$ tend to a real orthonormal basis. The limiting matrix of $i$ components of $(B-B_0)/\omega$ is symmetric by skew-adjointness, and has trace zero by $B^2=-I$. Denote it by
\[
                 \begin{pmatrix}b_0&e_0\\e_0&-b_0\end{pmatrix}.
\]
Applying $BV=-K$ to first order shows that this matrix sends $(c,s)^t$ to $(-d-c,s-q)^t$. Hence
\begin{equation}\label{be}
                  b_0=-1-cd+s q,\qquad e_0=-s d-cq .
\end{equation}
In particular these limits are unique. In computing the $i$ component, the $\mathbb{C}_i^2 j$ part of $K$ does not enter. Divided by $\omega$, the respective $i$ components of $K^*V$, $p_j^*K$ and $p_j^* Bp_j$ tend to
\[
          1-cd-s q,\quad t_j d+q,\quad
                         b_0(t_j^2-1)+2e_0 t_j-2 .
\]
The last constant $-2$ comes from the imaginary entry of $p_j$ paired with $B_0$.

If $|h_0|\to\infty$, subtracting the two equations first and dividing the $i$ components by $\omega h_0$ gives $d=0$. Division in the first equation by $\omega h_0^2$ gives $s q=1$, contradicting \eqref{smallcap}. Thus, taking a subsequence, we obtain a finite limiting $h_0$ satisfying
\begin{equation}\label{polelimit}
 h_0^2(1-cd-s q)+2h_0(t_j d+q)+b_0(t_j^2-1)+2e_0 t_j-2=0
 \qquad(j=1,2).
\end{equation}

Here is a direct contradiction for our fixed $M$. Write
\[
     m=M+\tfrac12,\qquad a= -b_0=1+cd-sq,\qquad b=-e_0=sd+cq .
\]
By \eqref{smallcap}, $q^2+(d-c)^2\le(5c^2-1)/3$. Hence $|d|,|b|\le3$,
\[
   a\ge 1+c^2-\sqrt{(5c^2-1)/3}\ge\tfrac12,\qquad
   |sq|\le\sqrt{(1-c^2)(5c^2-1)/3}\le\sqrt{4/15}<3/5 .
\]
Subtracting the two equations \eqref{polelimit} gives $h_0d=ma+b$, so
\[
       |d(h_0-mc)|=|m(1-sq)+b|\ge 2m/5-3>12.
\]
In particular $R_0=\sqrt{(h_0-mc)^2+m^2 s^2}>4$. Averaging the equations and substituting $h_0d=ma+b$ yields
\[
                  a(R_0^2+3/4)+2h_0s(1-a)-2=0.
\]
But $|1-a|\le a$ and $2|h_0s|\le R_0^2/m+2R_0$ by splitting $h_0=(h_0-mc)+mc$. Division by $a$ gives
\[
     0\ge(1-1/m)R_0^2-2R_0-13/4>0,
\]
which is impossible.
\end{proof}

\subsection{The injection used in both estimates}
Fix $\omega$ as in Lemmas~\ref{realplane}--\ref{atpole}. Set
\begin{equation}\label{Lchoice}
 \begin{aligned}
  L(j)&=\mathsf Q U_0,\qquad
  L(k)=\mathsf Q U_1/\sqrt{1+\omega^2/3},\qquad
  L(i)=\big(L(j)j+L(k)k\big)i .
 \end{aligned}
\end{equation}
This has \eqref{traceL}. The displayed columns $L(j),L(k)$ are independent over $\mathbb{R}$ in $\mathbb{C}_i^2$, and the last is a nonzero member of $\mathbb{C}_i^2 j$ by taking $\omega$ small and looking at $\omega=0$. Thus $L$ is injective. Its real adjoint satisfies
\begin{equation}\label{LL}
    LL^*w=\mathsf Q w,\qquad
    L^* w\in\operatorname{span}_{\mathbb{R}}\{j,k\}\qquad (w\in\mathcal U).
\end{equation}
Also $\mathsf Q w$ is never a real multiple of a nonzero $w=cU_0+sU_1$ since its component along $N,I_0$ is $c\omega^4 N+s\omega I_0$. This is the reason for including the term of order four in \eqref{Qreal}.

\section{The quadratic correction}\label{quadratic}
We now prove Proposition~\ref{quadraticclaim}. Use
\begin{equation}\label{bj}
       b_j=\binom{1}{\epsilon p_j},\qquad
       \alpha_j=a+2\epsilon\operatorname{Im}(p_j^*w)+\epsilon^2 p_j^* Bp_j ,
                \qquad j=1,2
\end{equation}
for a sufficiently small fixed $\epsilon>0$. These columns need no normalization. The identity $A^3=-A$ and the top entry of $I+A^2$ give
\begin{equation}\label{Aident}
 \begin{gathered}
     \lambda_0=1-|w|^2-|a|^2\ \ge0,\qquad
     |w|^2+|a|^2/2+|B|^2=1 ,\\
     w^*Bw=(\lambda_0-|w|^2)a,\qquad
     B^2w=-\lambda_0 w-(Bw)a ,\\
     |Bw|^2=\lambda_0|w|^2-(\lambda_0-|w|^2)|a|^2 .
 \end{gathered}
\end{equation}
The norm of $B$ here is the Lie algebra norm. For a field $W=[DA,A]$ let $\alpha=(\alpha_1,\alpha_2)$ and use the sets
\[
     Z_0=\{\alpha=0\},\qquad Z_1(W)=\{\alpha=W\alpha=0\}.
\]
In these two sections $Z_0$ denotes a set, distinct from the bracket notation of Section~\ref{algebra}.

\subsection{The lower block alone}
Start with $D=\mathsf{P}$. Write $W_P$ for its field. The motion is
\[
                W_P w=Bw,\qquad W_P a=W_P B=0 .
\]
We claim that for all sufficiently small $\epsilon>0$,
\begin{equation}\label{Pstrict}
       W_P^2 Q(w)>0\qquad\text{on }Z_1(W_P)\cap\{Bw\ne0\}.
\end{equation}
Suppose this fails along a sequence $\epsilon\downarrow0$. Set $m=|w|$, $b=|Bw|$ and
\[
               K=w/m,\qquad V=Bw/b,\qquad u=K^*V .
\]
The equations $W_P\alpha=0$ give $V\in\mathcal U$, and $u$ is imaginary. The quantity being tested, divided by $2b^2$, equals
\begin{equation}\label{Pscaled}
       Q(V)-\frac{\lambda_0 m^2}{b^2}Q(K)
                      -m\langle\mathsf Q K,V a/b\rangle .
\end{equation}
Take a subsequence on which $A,K,V$ have limits. We use the same letters in the limits when there is no ambiguity. By \eqref{bj}, $a\to0$. If $m$ has a nonzero limit, subtracting the equations for $\alpha_1,\alpha_2$ gives $\operatorname{Im} K_1\to0$.

If $0<\lim m<1$, then $b$ has nonzero limit, $u\to0$ by \eqref{Aident}, and \eqref{Pscaled} tends to $Q(V)-Q(K)>0$ by Lemma~\ref{realplane}. If $m\to1$, then
\[
       \frac{a}{b}=\frac{m u}{\lambda_0-m^2}\longrightarrow -u,\qquad
       \frac{\lambda_0 m^2}{b^2}\longrightarrow 1-|u|^2 .
\]
Thus the limiting value is precisely the strictly positive expression in \eqref{realineq}.

Finally, if $m\to0$ the limiting $B$ satisfies $B^2=-I$ because the limiting moment vanishes on $e$. In this case $b/m\to1$, $V\to BK$, and \eqref{Pscaled} tends to $Q(V)-Q(K)$. If $m/\epsilon\to\infty$ then $\operatorname{Im} K_1\to0$ and $K^*V\to0$ by subtracting \eqref{bj} and using $a=O(\epsilon m+\epsilon^2)$ in \eqref{Aident}. Lemma~\ref{realplane} again applies. If $m/\epsilon\to h_0<\infty$, eliminating $a$ with \eqref{Aident} and dividing \eqref{bj} by $\epsilon^2$ gives \eqref{atpolecond}. Lemma~\ref{atpole} proves strict positivity. This proves \eqref{Pstrict}. Fix such an $\epsilon$.

There are two sets left when $Bw=0$. If $w\ne0$, the equation for $B^2w$ gives $\lambda_0=0$, and the equation for $w^*Bw$ then forces $a=0$. Thus $|w|=1$ and $B=0$. The zero equations give the set
\begin{equation}\label{Uzero}
       \mathcal M=\{m(w): w\in\mathcal U,\ |w|=1\}
\end{equation}
in the notation of Section~\ref{location}. Here and below $m(w)$ denotes the off-diagonal matrix. If $w=0$ then $|a|=0$ or $1$, and \eqref{bj} excludes $1$ by smallness of $\epsilon$. The remaining set is
\begin{equation}\label{Ezero}
         \mathcal E=\{A:\ a=w=0,\ B^2=-I,\quad
                                  p_1^* B p_1=p_2^* B p_2=0\}.
\end{equation}
The two points $[p_1],[p_2]$ of the projective line of $e^\perp$ are distinct and nonorthogonal. Each equation expresses that its point lies on the great circle of $B$. Hence $\mathcal E$ consists of two opposite marks.

\subsection{Motion near the circle of off-diagonal marks}
Use the operator $D$ in \eqref{operator}, treating $h,\tau,\delta$ temporarily as independent nonnegative parameters. Write $W=[DA,A]$. To compute its components set
\[
   G(B)=B+hHB+\tau\langle B,Z\rangle Z,\quad
   p(w)=2L^*w,\qquad q=\delta La-3\delta^2 LL^* w .
\]
The blocks of $DA$ are $\delta p(w),q,G(B)$ in place of $a,w,B$. Thus
\begin{equation}\label{blockmotion}
 \begin{aligned}
 Wa&=\delta[p(w),a]-q^*w+w^*q,\\
 Ww&=q a+G(B)w-\delta w p(w)-Bq,\\
 WB&=w q^*-q w^*+[G(B),B].
 \end{aligned}
\end{equation}
With $d_A$ from \eqref{geotest}, these formulas give
\begin{equation}\label{blocksize}
 \begin{aligned}
 &Ww=O(d_A),\qquad Wa,WB,q=O(d_A^2),\\
 &W^2w=O(d_A^2),\qquad W^2a,W^2 B,Wq=O(d_A^3).
 \end{aligned}
\end{equation}
For example $Wq=\delta LWa-3\delta^2LL^*Ww=O(d_A^3)$, and $W$ does not differentiate the parameters. Bounds are uniform for bounded operators and small parameters.

We show that for all sufficiently small $\tau,h$, as $d_A>0$ tends to zero and
\begin{equation}\label{nearvanish}
             |\alpha|+|W\alpha|=o(d_A),
\end{equation}
there is a uniform positive lower bound for $W^2 Q(w)/d_A^2$. It suffices to prove this for sequences with $\tau,h\to0$. Indeed, failure of a positive bound for all small $\tau,h,d_A,(|\alpha|+|W\alpha|)/d_A$ would give such a sequence with limit superior at most zero. In what follows $\delta=0$ is allowed if $d_A>0$.

Take subsequential limits
\[
 w\to w_0,\quad (a,B,\delta)/d_A\to(\bar a,C_*,b_*),\qquad
       |\bar a|+|C_*|+b_*=1 .
\]
Here $w_0\in\mathcal U$ is unit by \eqref{bj}. The lower right block of $A^3=-A$ reads
\[
     -w a w^*-B w w^*-w w^*B+B^3=-B .
\]
After division by $d_A$ and compression to $w_0^\perp$ this gives $\operatorname{pr}_{w_0^\perp}C_*|_{w_0^\perp}=0$, where the complement is quaternionic. Also $w_0^*C_*w_0=-\bar a$ by \eqref{Aident}. By \eqref{blockmotion},
\[
        Ww/d_A\longrightarrow v=C_*w_0-b_* w_0 p(w_0).
\]
The vector $v$ is real-orthogonal to $w_0$. Equations \eqref{nearvanish}, \eqref{blocksize} and \eqref{bj} give $\operatorname{Im} p_j^*v=0$ for $j=1,2$, so $v\in\mathcal U$. Write
\[
    w_0=cU_0+sU_1,\qquad R=sU_0-cU_1,\quad v=tR,
       \qquad w_0^*R=\omega i.
\]
For this computation write $p=p(w_0)$ and $p'=p(R)$. We obtain
\begin{equation}\label{scaledblocks}
 \begin{aligned}
 C_* w_0&=tR+b_*w_0p,\qquad \bar a=-t\omega i-b_*p,\\
 C_*R&=(tR+b_*w_0p)\omega i-w_0t(1-\omega^2),\\
 q/d_A^2&\longrightarrow q_0=-b_* t\omega L(i)-5b_*^2\mathsf Qw_0 .
 \end{aligned}
\end{equation}
For the second line decompose $R=w_0\omega i+(R-w_0\omega i)$, use the zero compression on the second summand and skew-adjointness. For the last line use $Lp=2LL^*w_0$ and \eqref{LL}. The numbers $t,b_*$ cannot both vanish. Otherwise $C_* w_0=\bar a=0$ and the compression identity gives $C_*=0$, contradicting normalization.

Differentiating \eqref{blockmotion} gives
\[
 \lim W^2w/d_A^2=w_0 q_0^*w_0-q_0+C_* tR-b_* t(Rp+w_0 p').
\]
Indeed $[G(B),B]/d_A^2\to0$ as $h,\tau\to0$, and the derivative of $q a-Bq$ is $O(d_A^4)$. On expansion the right side is
\begin{align}
 &t^2\{R\omega i-w_0(1-\omega^2)\}
      +5b_*^2\{\mathsf Q w_0-w_0(\mathsf Qw_0)^*w_0\}\nonumber\\
 &\quad
 +t b_*\{w_0 p\omega i-Rp-w_0p'
                  +\omega(L(i)-w_0 L(i)^*w_0)\}.\label{accel}
\end{align}
The last brace is in $\mathbb{C}_i^2 j$ by \eqref{Lchoice}--\eqref{LL}, and $\mathsf Q w_0\in\mathbb{C}_i^2$. Thus in
\[
          W^2Q(w)/2=Q(Ww)+\langle\mathsf Qw,W^2w\rangle
\]
there is no mixed $t b_*$ term in the normalized limit. The coefficient of $t^2$ is the strictly positive expression in \eqref{realineq} for $V=R$, $K=w_0$. The coefficient of $5b_*^2$ is
\[
   |\mathsf Qw_0|^2-\operatorname{Re}\big(((\mathsf Qw_0)^*w_0)^2\big)>0 .
\]
It is at least the squared length perpendicular over $\mathbb{R}$ to $w_0$, which is positive by the last observation in Section~\ref{test}. This proves the asserted uniform bound by compactness.

\subsection{Motion near the two opposite marks}
Choose the rotation $Z$ of Section~\ref{S4input} up to conjugacy in $\operatorname{Sp}(2)$ so that at the two marks \eqref{Ezero},
\begin{equation}\label{Zchoose}
       \langle B,Z\rangle\ne0,\qquad
              p_1^*[Z,B]p_1\ne0 .
\end{equation}
Both conditions are open dense on the orbit of the prescribed nonzero simple rotation. Indeed the orbit spans $\mathfrak{so}(5)$ and is connected and real analytic. Both are nonvanishing conditions for nonzero linear maps on this algebra. For the second one, move the unit representative $p_1/|p_1|=u$ with velocity $(Bu)i$. The derivative of $u^*Bu$ is $-2i$, and this velocity is generated by the group action. This proves the assertion and allows simultaneous conjugation of $a_0,H,Z$ in Section~\ref{S4input}.

Set
\[
    \Upsilon(B)=\sum_{j=1}^2|p_j^* Bp_j|^2,\qquad
    \psi(A)=Q(w)+C_2\Upsilon(B).
\]
We claim there is a fixed $C_2>0$ so that with $h=\delta=0$, for every sufficiently small $\tau>0$,
\begin{equation}\label{taustrict}
          W^2\psi>0\qquad\text{on }Z_1(W)\setminus\mathcal M.
\end{equation}
In fact with these parameters $z_0=\langle B,Z\rangle$ is constant under $W$ and
\[
       Ww=(B+\tau z_0 Z)w,\qquad
       WB=\tau z_0[Z,B],\qquad Wa=0 .
\]
Consequently
\begin{equation}\label{upsilon}
 \frac{W^2\Upsilon}{2}=\tau^2z_0^2\sum_j
 \left\{|p_j^*[Z,B]p_j|^2+
  \langle p_j^*Bp_j,p_j^*[Z,[Z,B]]p_j\rangle\right\}.
\end{equation}
This is $O(\tau^2 |B|^4)$ everywhere and bounded below by a positive multiple of $\tau^2$ near $\mathcal E$ by \eqref{Zchoose}.

Suppose no fixed $C_2$ works for all sufficiently small positive $\tau$. For $C_2=n$ choose a failure with $0<\tau<1/n$ and send $n$ to infinity. Any limit belongs to $Z_1(W_P)$. If the limit lies outside $\mathcal M\cup\mathcal E$, \eqref{Pstrict} and $n\tau^2\to0$ give a contradiction. For a limit in $\mathcal M$ we have $d_A>0$ along the sequence since $\alpha=0$ and the points are outside $\mathcal M$. The bound following \eqref{nearvanish} and \eqref{upsilon} give the same contradiction after division by $d_A^2$.

At a limit in $\mathcal E$, $|W^2Q|\le C |w|^2$, so a failure implies $|w|/\tau\to\infty$ by \eqref{upsilon}. Pass to a limit $w/|w|\to K$. Dividing $W\alpha=0$ by $|w|$ gives $V=BK\in\mathcal U$ in the limit, since $WB=O(\tau)$. The limiting $B$ satisfies \eqref{atpolecond} with $h_0=0$. Moreover $W^2w/|w|\to B^2K=-K$, whence
\[
          \frac{W^2 Q}{2|w|^2}\longrightarrow Q(V)-Q(K)>0
\]
by Lemma~\ref{atpole}. This completes the proof of \eqref{taustrict}.

\subsection{Combining the quadratic forms}
Fix $C_2$ as above and fix $\tau>0$ sufficiently small for both \eqref{taustrict} and the bound near $\mathcal M$. There are constants $\eta_0,c_2>0$ such that for $h,\delta$ sufficiently small with $\delta>0$,
\begin{equation}\label{strictrelative}
        |\alpha|+|W\alpha|\le\eta_0 d_A\quad\Longrightarrow\quad
                  W^2\psi\ge c_2 d_A^2 .
\end{equation}
Indeed, if this fails as $\eta_0,c_2,h,\delta\to0$, at a limit with $d_A>0$ we contradict \eqref{taustrict}. At a limit with $d_A=0$ we use the uniform estimate following \eqref{nearvanish}. The extra term $W^2\Upsilon$ is $O(d_A^4)$ by \eqref{blocksize}.

Uniformly we have $|W^2\psi|+|W^2\alpha|\le C d_A^2$, again by \eqref{blocksize}. Take
\begin{equation}\label{Psichoice}
                 \Psi=\Phi+\eta\psi
\end{equation}
with fixed $\eta>0$ so small that $\eta C<\eta_0^2/4$. Then
\[
      W^2\Psi=2|W\alpha|^2+2\langle\alpha,W^2\alpha\rangle+\eta W^2\psi .
\]
If $|\alpha|\le \eta_0 d_A/2$, the first and last terms together dominate a positive multiple of $d_A^2$, using \eqref{strictrelative} or $|W\alpha|>\eta_0 d_A/2$. The middle term in absolute value is at most $2C|\alpha|d_A^2$. Since $d_A$ is bounded, this proves $W^2\Psi\ge c_3d_A^2$ where $|\alpha|\le c_4 d_A$ for suitable fixed $c_3,c_4>0$. Everywhere else $\Phi\ge c_4^2d_A^2$ and $W^2\Psi\ge-C' d_A^2$. Given $c_0>0$, taking $\beta>0$ small proves \eqref{combinedtest}, and thus Proposition~\ref{quadraticclaim}.\hfill$\square$

\section{The last variation and the two submersions}\label{finish}

With the choices in Proposition~\ref{quadraticclaim}, set $Y_j=b_j b_j^*$. We work at the scale $\widehat g=4g$. Thus the initial source cometric here is $C/2$. The height calculation on each round line adapts \cite[Sections 5--7]{LXCP}. The extension across singular pairs and the relative estimate at $\mathcal M$ are needed for the quaternionic product.

\subsection{Two analytic mixed heights}
At a regular pair choose unit lifts with $p^*q=c_0=\cos\theta>0$. Write
\[
  S=\sin\theta,\quad q=c_0p+S u,\qquad v=-S p+c_0u,
                 \qquad A=up^*-pu^*=vq^*-qv^* .
\]
Here $u=Ap$, $v=Aq$, $x=S^2=1-c$, $z=1-2x$. For a Hermitian matrix $Y=bb^*$ set
\[
       f_Y=2\operatorname{Im}(u^*Yp)=2\operatorname{Im}(v^*Yq),\qquad
       L_p(\xi)=\langle u f_Y,\xi\rangle,\quad
       L_q(\eta)=\langle v f_Y,\eta\rangle.
\]
The equality follows by the real rotation from $(p,u)$ to $(q,v)$. We have
\begin{equation}\label{heightnorm}
                        |f_Y|^2=|b^* A b|^2 .
\end{equation}
Indeed $u^*Yp$ and $(b^*u)(p^*b)$ have equal norms and real parts, and $b^* A b$ is twice the imaginary part of the latter. The common change of gauge conjugates $f_Y$ and preserves $L_p,L_q$. For the calculation on the common flat we need two bilinear forms that have the values
\[
     Sc_0\langle u,\xi\rangle L_q(\eta),\qquad
     Sc_0\langle v,\eta\rangle L_p(\xi)
\]
respectively whenever \emph{one} input is angular. There is a choice of the other entries that is real analytic on all of $X^2$.

Put $t_{pq}=-(I-qq^*)pp^*q$, $D_{pq}=\rho_q\mu_p$. On $T_qX$ set $b_Y(a)=\operatorname{Im}(a^*Yq)$ and use the real trilinear form
\[
 \mathcal T_{Y,q}(t,a,d)=
    \langle t b_Y(a),d\rangle+\langle t b_Y(d),a\rangle
                            +\langle a b_Y(t),d\rangle .
\]
The subscript $q$ also indicates the lift used for all three tangent vectors. Right multiplication by an imaginary quaternion is skew-adjoint. Thus
\[
       \mathcal T_{Y,q}(t,t,d)=2\langle t b_Y(t),d\rangle,\qquad
       \mathcal T_{Y,q}(t,a,t)=0 .
\]
Define, without dividing by any angle-dependent function,
\begin{equation}\label{smoothheight}
 \begin{aligned}
   P_{1,Y}(p,q;\xi,\eta)&=\mathcal T_{Y,q}(t_{pq},D_{pq}\xi,\eta),\\
   P_{2,Y}(p,q;\xi,\eta)&=-P_{1,Y}(q,p;\eta,\xi).
 \end{aligned}
\end{equation}
Both expressions are independent of the choices of unit representatives at $p$ and $q$. For example, under $q\mapsto qh$ all three arguments in the first line are multiplied by $h$ on the right, while the values of $b_Y$ are conjugated by $h$. The formulas in analytic local lifts are polynomial in the lifted variables. They vanish at coincident and cut pairs since $t_{pq}=t_{qp}=0$ there.

At a regular pair $t_{pq}=Sc_0v$, $D_{pq}u=v$ and $2b_Y(v)=f_Y$. Hence $P_{1,Y}(u,\eta)=Sc_0 L_q(\eta)$, $P_{1,Y}(\xi,v)=0$. On reversing the pair the new angular velocities are $-v,-u$ and the new $f_Y$ equals $-f_Y$. The minus sign in \eqref{smoothheight} therefore gives $P_{2,Y}(\xi,v)=Sc_0 L_p(\xi)$, $P_{2,Y}(u,\eta)=0$. We omit the point arguments from now on.

Define the source tensor $\mathcal H$ by its quadratic evaluation
\begin{equation}\label{heightB}
    \mathcal H[(\xi,\eta)]
       =4(P_{1,Y_1}-P_{2,Y_1})(\xi,\eta)
                    -4(P_{1,Y_2}+P_{2,Y_2})(\xi,\eta).
\end{equation}
It has zero block on the two angular directions. Its evaluation on one angular and one arbitrary input vanishes at every regular pair with $\Phi=0$, by \eqref{heightnorm}.

\subsection{The inverse metric and its two-jet}
For $U=(U_1,U_2)$ put $A_1=\mu_p U_1,\ A_2=\mu_q U_2$ in the next formula. The two further source tensors are
\begin{equation}\label{twoforms}
 \begin{aligned}
 \mathcal J[U]&=-4x\langle\alpha_1(A_1),\alpha_1(A_2)\rangle
                -4(1-x)\langle\alpha_2(A_1),\alpha_2(A_2)\rangle,\\
 \mathcal P[U]&=4\Psi(A_1,A_2),
 \end{aligned}
\end{equation}
where $\Psi$ in two slots is the symmetric polarization of \eqref{Psichoice}. These are smooth even at coincident and cut pairs because $x=1-|p^*q|^2$ and the moment maps are smooth. All three source tensors have zero diagonal blocks.

For the final path let
\begin{equation}\label{finalpath}
      g(v)^{-1}=\tfrac12 C-\tfrac14 v r\,\mathcal H
                     -\tfrac14v^2(r^2\mathcal J+\beta\mathcal P).
\end{equation}
Here $v$ denotes the real path parameter. In particular $g(0)=\widehat g$. In actual columns $CU,CV$ the metric coefficients of $v$ and $v^2$ are, in source coordinates,
\begin{equation}\label{sourcecoeff}
      r\,\mathcal H,\qquad
          r^2(\mathcal J+\tfrac12\mathcal H C^{-1}\mathcal H)
                              +\beta\mathcal P .
\end{equation}
This follows by multiplying out the inverse in \eqref{finalpath}. Positivity of the metric for small parameters follows by compactness and the uniform bounds of Sections~\ref{assembly}--\ref{bounds}.

At a common flag use the parallel frame from \eqref{parallel} scaled to
\begin{equation}\label{Eframe}
            E_3=\ell X_+/2,\qquad E_4=X_-/2,\qquad
                        \ell=(1+2T)^{-1}.
\end{equation}
Its squared area at $v=0$ is $\ell^2(1+2F_r)$. Use local frames of the transverse disks agreeing with these at the centers. All minima below are minima of the curvature numerator with these frames. Their comparison to sectional curvature uses the uniform positive lower and upper bounds on squared areas.

The first coefficient of the numerator vanishes on the family by \eqref{surface} since $\mathcal H$ vanishes on angular pairs along every common flat. On the source columns for $E_3,E_4$, the values of $\mathcal P$ are $\ell^2\Psi(A),-\Psi(A)$ on the diagonal and zero in the mixed slot. Since $E_3 A=\ell r W_r(A)$ and $E_4 A=0$, its contribution in \eqref{surface} is $\ell^2 r^2 W_r^2\Psi(A)/2$. Thus the exact coefficient of $v^2$ after minimizing on a transverse disk is
\begin{equation}\label{mincoeff}
                  r^2\left(\mathcal B_{s,r}+
                            \frac{\beta\ell^2}{2} W_r^2\Psi(A)\right) .
\end{equation}
Here $\mathcal B_{s,r}$ is the reduced numerator coefficient \eqref{schur} for the path with first coefficient $\mathcal H$ and second coefficient $\mathcal J+\frac12\mathcal H C^{-1}\mathcal H$ on $C$ columns. Scaling its first coefficient by $r$ and second by $r^2$ multiplies the reduced coefficient by $r^2$. A term occurring only at second order does not enter the linear covector $dN_1$ of \eqref{schur}.

\subsection{A relative estimate at the simultaneous zeros}
At $s=r=0$ Appendix~\ref{appheight} proves
\begin{equation}\label{heightgain}
 \begin{aligned}
    \mathcal B_{0,0}
       &=q_T(x)|\alpha_1(A)|^2+q_T(1-x)|\alpha_2(A)|^2,\\
    q_T(x)&=\frac{Tx+3T+2}{4(2T+1)^2(3T+2-2Tx)}
                                      \ \ge\ \frac{\ell^2}{4}.
 \end{aligned}
\end{equation}
The calculation includes all plane tilts. We will use the following uniform relative bound, with a constant $C_6$ independent of the marked pair and of small $s,r$,
\begin{equation}\label{relativeB}
  |\mathcal B_{s,r}-\mathcal B_{0,0}|
              \le C_6(|s|+r)\big(\Phi+d_A^2\big).
\end{equation}

First there is an absolute bound $O(|s|+r)$. In the plane-only disks of Section~\ref{motion}, the three entries $B_\perp,m_\perp,N_2$ in the minimization formula of Section~\ref{geometry} are smooth functions of the spatial two-jets of the metric and variations and the central frame data. The estimate
\[
   \|C-C_0\|_{C^2}\le C'\big(|s|+r+r^{3/2}+r^3\big)
\]
follows from \eqref{gstar}, including on the scaled supports. In the other disks the same rate holds through every fixed order in base coordinates. The coefficient matrices $B_\perp$ have a common positive lower eigenvalue, so inversion preserves the bound. This proves \eqref{relativeB} wherever $\Phi+d_A^2$ has a fixed positive lower bound.

The remaining limiting marks are precisely $\mathcal M$. No scaled cutoff occurs on a fixed neighborhood of their common flags for $r$ small. Indeed the pole of $m(w)$ is perpendicular to $e$. Where $|z|\le1/8$ the pole of the line is determined smoothly by the pair of points, while a scaled term requires that pole to approach $[e]$. Outside this region the scaled terms vanish. On such a fixed neighborhood treat $\delta$ in $D$ as an independent real variable near zero, keeping $h$ as in \eqref{operator}. Denote the extended coefficient by $\widetilde{\mathcal B}_{s,r}(A,\varphi,\delta)$, with $\varphi$ the two local phase coordinates. Then
\[
  \|\widetilde{\mathcal B}_{s,r}-\mathcal B_{0,0}\|_{C^2(A,\varphi,\delta)}
                \le C'(|s|+r).
\]
In fact $E=TI+rD$ has this rate with all indicated derivatives, and the unscaled changes to $C$ have the same rate in every fixed spatial norm. The smooth disk formula gives the assertion, with $\mathcal B_{0,0}$ independent of $\delta$.

We verify that the difference and its full first differential vanish on $\{\delta=0,\ A\in\mathcal M\}$. There $DA=0$, so the mark is constant on the flat and $\alpha=0$ everywhere on it. Work first at regular pairs. Let $H_1$ be the first covariant variation on actual vectors, with $H_1(CU,CV)=\mathcal H(U,V)$. It vanishes on one tangent and one arbitrary vector along this flat, by \eqref{heightnorm}--\eqref{heightB}. Moreover $(\nabla_N H_1)(X,Y)=0$ for any $N$ and tangent $X,Y$. To see this, extend $X,Y$ as local angular fields using $C$. The two-angular block vanishes on all nearby regular pairs, and the terms differentiating the fields vanish by the one-tangent assertion. Tangential derivatives on one tangent and one arbitrary input vanish by total geodesy. Koszul now gives zero first variation of the second fundamental form on the entire regular patch. Codazzi gives zero first variation of the curvature entries with three tangents. Hence $dN_1$ vanishes on the plane fiber. It also annihilates the tangent space of the common section since $N_1$ vanishes on that section. These spaces span the full flag tangent space.

For the fixed second coefficient $N_2$, use Gauss on the smoothly parametrized flats of Section~\ref{motion}. Its extrinsic part is quadratic in the first variation of the second fundamental form, which we just showed vanishes. Its intrinsic part is \eqref{surface} applied to the tangential entries of $\mathcal J+\frac12\mathcal H C^{-1}\mathcal H$, since the first tangential coefficient vanishes identically on every common flat. The $\mathcal J$ entries are quadratic in $\alpha$ and the other entries pair two one-angular evaluations of $\mathcal H$. In each product both factors vanish identically in the flat coordinates at the specified mark and $\delta=0$. Thus each product and every first derivative in $(A,\varphi,\delta)$ vanish as functions of the flat coordinates there. Differentiating twice in those coordinates preserves this vanishing. This proves $N_2=d_{A,\varphi,\delta}N_2=0$. The correction $-m_\perp^t B_\perp^{-1}m_\perp/4$ has the same property since $m_\perp=0$. By smoothness on the full disk charts, these statements for the reduced coefficient and its first derivatives extend to marked endpoints by varying the phases on the same circle. Formula \eqref{heightgain} gives the same vanishing for $\mathcal B_{0,0}$.

Finally the linear map $w\mapsto(\operatorname{Im}p_j^*w)_j$ has kernel $\mathcal U$. By \eqref{bj} the distance of $w$ to $\mathcal U$ is at most $C'(|\alpha|+|a|+|B|)$. The norm identity in \eqref{Aident} gives the same bound for the additional cost of normalizing the projection to length one. Distances on the embedded moment orbit are locally comparable to ambient distances, and both phases are free. Hence for $\delta=r^2$ the squared distance to the vanishing locus is bounded by $C'(\Phi+d_A^2)$. Taylor's theorem in the marked coordinates and $\delta$, using the $C^2$ bound and the two vanishing statements, gives \eqref{relativeB}.

\subsection{Strict positivity and the target metrics}
Apply Proposition~\ref{quadraticclaim} with $c_0=1/2$ and take its $\beta$ in \eqref{finalpath}. Equations \eqref{combinedtest} and \eqref{heightgain} give
\[
 \mathcal B_{0,0}+\tfrac{\beta\ell^2}{2}W_r^2\Psi
       \ge \tfrac{\ell^2}{2}\big(\tfrac12\Phi+\beta W_r^2\Psi\big)
       \ge \tfrac{\ell^2 c_1}{2}(\Phi+d_A^2).
\]
Choose $s>0$ small enough for the conclusion at $\mathcal D$ and then $r>0$ small, with $C_6(s+r)\le\ell^2c_1/4$. By \eqref{relativeB} the parenthesis in \eqref{mincoeff} is at least $c_5(\Phi+d_A^2)$ with $c_5=\ell^2c_1/4$. It is at most $C_5(\Phi+d_A^2)$ by \eqref{blocksize} and \eqref{Psichoice}. Since $d_A\ge\delta=r^2$, the reduced coefficient in \eqref{mincoeff} is at least $c_5r^6$. At a mark of $\mathcal M$ we have $\Phi=0$ and $d_A=r^2$, giving the upper bound $C_5r^6$ there.

The Taylor remainder of the minimized numerator on the common disks is uniformly $O(|v|^3)$. In the charts varying the plane alone, all derivatives in $v$ and the disk variables through any fixed order use only the two-jets of the inverse metric and its coefficients in the base variables, which are uniformly bounded. The other charts have smooth convergence. The disk Hessians are uniformly positive on sufficiently small closed disks. The displacement of a minimizing point is $O(|v|)$ by this bound and the gradient estimate at the center. In particular the minimum is interior. Differentiating its critical point equation twice gives bounded first and second derivatives of the displacement in $v$. The derivative of the minimized value is the partial derivative in $v$ at the minimum, so its third derivative is bounded. This proves the remainder assertion.

Set
\begin{equation}\label{actualfinal}
                   v=r^7,\qquad g_{\rm final}=g(r^7).
\end{equation}
The common tube now has a positive lower bound of order $r^{20}$, since $v^2r^6=r^{20}$ and $v^3=r^{21}$. A disk over $\mathcal M$ supplies a matching upper bound for the minimum. The last path changes the metric by $O(r^8)$ in $C^2$ on the whole manifold, using \eqref{finalpath} and the uniform bounds on the cometric and its inverse. This preserves the lower bound of order $r^7$ near $\mathcal{O}$ in \eqref{Olower}, up to a fixed positive factor, and the positive lower bound on the compact remainder for fixed $s$.

All changes to $C_E/2$ in the final cometric have only mixed blocks. In particular both base metrics are the same metric $b_r$ on $X$ given, relative to its symmetric metric, by
\begin{equation}\label{basefinal}
             b_r^{-1}(p)=\tfrac12(I+\rho_p E\mu_p)
                       =\tfrac{1+T}{2}I+\tfrac r2\rho_p D\mu_p .
\end{equation}
Thus both coordinate projections are Riemannian submersions by Section~\ref{geometry}. The operators $D$ stay bounded on the fixed finite-dimensional Lie algebra, so the last term in \eqref{basefinal} is $O(r)$ in each spatial $C^k$ norm. Inverting gives $(1+T)b_r/2\to g_X$ in $C^\infty$, where $g_X$ is the symmetric metric on $X$. This completes the proof of Theorem~\ref{main}.\hfill$\square$

\smallskip\noindent{\bfseries\color{teal}Order of choices.}\enspace{}
First choose $M,\omega,L,\epsilon$ and the frame for $Z,H$ by Sections~\ref{test}--\ref{quadratic}. Fix the data of Lemma~\ref{bridge}. The smallness conditions for $\tau>0$ in Sections~\ref{location}, \ref{transition} and \ref{quadratic} are simultaneous. Then fix $\Lambda$ large and use $\Psi,\beta$ from Proposition~\ref{quadraticclaim}. Finally fix $s>0$ small before taking $r>0$ small. The last amplitude is given by \eqref{actualfinal}.

\clearpage
\begin{cor}\label{analytic}
For each sufficiently small $r>0$ there is a real analytic family $g_{r,t}$, $|t|\le1$, with both projections Riemannian submersions onto the same analytic base $(X,b_r)$ of \eqref{basefinal}, independent of $t$. The inverse metric is quadratic in $t$. For constants $c,C>0$ independent of $r,t$,
\begin{equation}\label{analyticrate}
               c t^2 r^{20}\le\min\sec_{g_{r,t}}\le C t^2 r^{20}.
\end{equation}
At $t=0$ there is a flat plane at every point. The assertion of analyticity concerns the spatial variables and $t$ for fixed $r$.
\end{cor}
\begin{proof}
For smooth metrics use \eqref{finalpath} with $v=t r^7$. The remainder is $O(|t|^3 r^{21})$, so the same proof gives \eqref{analyticrate}. We construct an analytic approximation preserving the common flats at $t=0$ and the vanishing of the linear term there. A general approximation of a positive member alone would give no control as $t\to0$.

Write $B_r=(C_E-C)/2$ and let
\[
    d=4c(1-c),\qquad P_i=d I-\nabla_i c\otimes d_i c ,
                    \qquad c=|p^*q|^2 .
\]
Here $c$ denotes the function of the pair. On the regular set $P_i$ is $d$ times orthogonal projection off the angular line. Since $B_r$ kills angular columns and vanishes near the singular pairs,
\[
  B_r\big((\xi,0),(0,\eta)\big)=L_r(P_1\xi,P_2\eta)
\]
for the smooth mixed pairing $L_r$ obtained by dividing that block of $B_r$ by $d^2$ and extending by zero. The $P_i$ are analytic.

Approximate $L_r$ in $C^6$ by real analytic pairings. Indeed, embed $X$ by its rank-one projections in the Euclidean space of Hermitian matrices with pairing $\operatorname{Re}\operatorname{tr}(UV)/2$. The induced metric is the symmetric metric. Orthogonal projection onto the tangent space at $P$ sends $Y$ to $PY(I-P)+(I-P)YP$. Use these projections to represent the pairing by an ambient matrix. Extend its entries smoothly with compact support by a tubular neighborhood. Convolution with Euclidean Gaussians gives analytic approximations converging in $C^6$ on the compact product. Restrict back to the tangent spaces.

Use these pairings with $P_1,P_2$ as above and transpose the mixed block on the other side. For each $r$ choose the approximation so close that the resulting analytic operator $C^\omega$ satisfies
\[
                  \|C^\omega-C\|_{C^6}\le r^{12}.
\]
The diagonal blocks stay fixed. Replace $C$ by $C^\omega$ in \eqref{finalpath}. All other tensors there are already analytic by \eqref{smoothheight} and \eqref{twoforms}. At $t=0$ Section~\ref{motion} still applies. On regular pairs the two factors $P_i$ give the required vanishing on angular columns and first derivatives on angular pairs. At singular pairs both $P_i$ vanish. The common flat immersions and \eqref{parallel} are therefore unchanged. Every pair belongs to a common circle, including coincident and cut pairs.

The disk Hessians stay uniformly positive and the linear numerator still vanishes on the common family. The coefficient $\mathcal B_{s,r}$ changes by $O(r^{12})$ by \eqref{schur}, since the matrices being inverted have a uniform positive lower bound. In the charts varying only the plane, this estimate uses just $C^2$ control in the base variables. In the other charts it uses at most $C^4$ control. The motion term in \eqref{mincoeff} is unchanged, and the uniform third-derivative bound for the minimized numerator persists, using at most $C^5$ control in the latter charts. Thus the error in the quadratic coefficient is $O(r^{14})$, smaller than its lower bound of order $r^6$. The other tubes and the compact remainder retain their lower bounds up to constant factors by $C^2$ continuity with error $O(r^{12})$. This proves \eqref{analyticrate}.
\end{proof}

\smallskip\noindent{\bfseries\color{teal}Varying the two targets.}\enspace{}
For $t=1$ one can also prescribe two smooth base metrics $b^{(1)},b^{(2)}$ independently in a $C^2$ ball of radius $c' r^{20}$ around $b_r$ for a uniform $c'>0$. Replace just the diagonal blocks of $g_{r,1}^{-1}$ by the two prescribed cometrics. The metrics and their inverses have uniform $C^2$ bounds and uniform positive lower eigenvalue bounds. In a fixed finite atlas the sectional curvatures therefore change by at most a constant times the $C^2$ size of the change, by the coordinate curvature formula on unit frames. Taking $c'$ small preserves strict positivity by \eqref{analyticrate}. Analytic targets give an analytic total metric.

\appendix
\section{The orbit with inner product one half}\label{appD}
We give the calculation from \cite[Sections 3--4]{LXCP} in the present normalization so the proof does not require an existence theorem for the complex product.

Take a smooth cutoff $\chi_D$ supported where $1/8<c<3/8$ and equal to one near $1/4$. Set
\[
 \Pi_i^D=\tfrac43\big(|d_i c|^2 I-\nabla_i c\otimes d_i c\big),\qquad
 h_D[U]=2\chi_D(c)(c-\tfrac14)
             \langle\mu_p\Pi_1^D U_1,\mu_q\Pi_2^D U_2\rangle .
\]
Here $|d_i c|^2=4c(1-c)$ for the initial symmetric metrics. Each $\Pi_i^D$ kills the angular line, as required in Section~\ref{motion}. Replacing $C_0$ by $C_0-2s h_D$ has first covariant variation on $C_0 U,C_0 V$ equal to $h_D(U,V)$ by inversion.

For a center of $\mathcal{D}$ choose
\[
 \begin{aligned}
 p&=(1,1,0)^t/\sqrt2,& A&=i\operatorname{diag}(1,-1,0),& x&=Ap,\\
 q&=(1,0,1)^t/\sqrt2,& B&=i\operatorname{diag}(1,0,-1),& y&=Bq .
 \end{aligned}
\]
It suffices to work at this representative. The exponentials of $A,B$ translate the two circle coordinates with speed matrix having diagonal $1$ and off-diagonal $1/2$, hence act transitively on the phase torus. On the projected flat \eqref{torus} the moments stay fixed and $c=1/4$. The two phases vary independently without changing $c$. Hence $d_1c(x)=d_2c(y)=0$ and $\Pi_1^D x=x$, $\Pi_2^D y=y$. Thus the three entries after removing $c-1/4$ are $0,b,0$ with $b=\langle A,B\rangle=1/2$. Since $|dc|^2_{g_0^{-1}}=3$, formula \eqref{nonlinear} gives $3b^2s^2/4$ at the center. The higher metric terms coming from inversion have a factor $(c-1/4)^2$, with zero first jet and zero tangential second derivatives there. By \eqref{surface} the mixed derivative with a flag velocity is $b m$, where $m$ is the derivative of $\operatorname{Hess}_{g_\times} c(U,V)$. The function $c$ on the lifted surface does not use the group component.

The compact group of simultaneous scalar left multiplications by $e^{it}$ fixes the representative and its columns. Its fixed tangent space consists of complex entries since it acts by conjugation in the indicated gauges. Averaging preserves $m$ and decreases the nonnegative quadratic cost $Q_T$. On the complex fixed space the moments are the same trace-free matrices as on the complex projective plane. We may further average by complex conjugation with both columns reversed. On the complex fixed space conjugation is induced by scalar left multiplication by $j$, followed by restoring the gauge. Thus the base velocities are real and the column variations imaginary, using the corresponding gauges. The split data in the averaged variations are given by real orthonormal two-frames, the second member being the angular column divided by $i$. By simultaneous real rotations we may fix the second frame and vary the first by a real skew matrix $K$. Modulo changes of column basis the remaining tilts are $\dot V_1=iu e_3,\ \dot U_2=iv e_2$.

Identify a real skew matrix with its cross-product vector. Then
\[
 \dot W_1=-up,\quad\dot W_2=-vq,\quad w=-up-vq,\quad
 \dot M=[[K,A],B]+\dot W,\qquad a_1=K_{32}+w_1
\]
where $a$ is the vector of $\dot M$. The first two identities follow by taking the brackets of $A$ with $iu(e_3p^t+pe_3^t)$ and of $iv(e_2q^t+qe_2^t)$ with $B$. The three entries of $a$ are free for fixed $u,v$ since the eigenvalue differences for both diagonal matrices are nonzero. On the split part the mixed Hessian is
$\operatorname{tr}([A,pp^*][B,qq^*])$ and its derivative is $2K_{32}$. In fact, $[A,pp^*]$ has entries $i,-i$ at $12,21$, and $[B,qq^*]$ has the same entries at $13,31$. Commuting the former with $K$ and taking the trace of the product with the latter gives the stated derivative. The two tilts contribute $(u+v)/\sqrt2$, using the first-factor Hessian
$2\operatorname{Re}(x^*qq^*x')-2c\operatorname{Re}(x^*x')$ and its counterpart. Hence $m=2a_1-3w_1$.

On the real skew subspace $\mu\rho$ acts by $R_0=2I-pp^t-qq^t$. Thus in variables $(a,u,v)$, $m$ has coefficient vector $b_0=(2,0,0,3/\sqrt2,3/\sqrt2)^t$ and \eqref{base} gives the quadratic cost matrix
\[
 L=(T I_3\;\; {-2p}\;\; {-2q}),\qquad
 B_T=\operatorname{diag}(T^3 I_3/8,1/2,1/2)+(3T/8)L^t(I+TR_0)^{-1}L .
\]
For $T=20$ direct multiplication yields
\[
 B_{20}^{-1} b_0=
 \left(\tfrac{2749}{143000},\,\tfrac{993}{114400},\,\tfrac{993}{114400},
              \,\tfrac{213\sqrt2}{520},\,\tfrac{213\sqrt2}{520}\right)^t .
\]
Completing the square in $Q_T+sbm+3s^2b^2/4$ leaves
\[
               b^2s^2\left(\tfrac34-\tfrac14 b_0^t B_{20}^{-1} b_0\right)
                       =\frac{18013}{572000}s^2>0
\]
for $s\ne0$. By \eqref{schur} this removes a fixed small tube of $\mathcal{D}$ for every sufficiently small positive $s$.

\section{Height calculation with all plane tilts}\label{appheight}
We prove \eqref{heightgain} in the normalization of \eqref{Eframe}. The two-sphere calculation follows \cite[Sections 5, 7]{LXCP}. We first justify the reduction from all 28 tilt directions on the quaternionic product.

\subsection{Reduction at a regular common pair}
Work first on the regular part of the common family at $s=r=0$, so the background is $4g_0$. Use $c_0=\cos\theta$, $S=\sin\theta$, $x=S^2$. At the two points in the unit sphere model of their line write
\[
                   b(p)=c_0 n-S d,\qquad b(q)=c_0 n+S d .
\]
The support is the plane spanned by the orthonormal vectors $n,d$. Each unit imaginary quaternion $h$ gives a normal vector to this support in the line model. Indeed the tangent vectors $u h$ and $v h$ of Section~\ref{finish} have sphere images of length two, both equal to twice
\[
         N_h=u h p^*-p h u^*=v h q^*-q h v^* .
\]
The map $h\mapsto N_h$ extends to a linear isometry of the three-dimensional real spaces. Along the common flat the lift pairs rotate by real matrices, so $N_h$ and each $f_{Y_j}$ remain constant. The source angular-normal data prescribed in \eqref{heightB} are linear in the two normal vectors $N_{f_{Y_1}}$, $N_{f_{Y_2}}$.

For precision, only the one-angular values of the covariant first coefficient along the flat are needed, provided its two-angular block vanishes on all nearby regular pairs. Indeed its covariant derivatives on two angular fields in any direction are determined by differentiating that vanishing, as in Section~\ref{finish}. Tangential derivatives of one-angular entries use only their restrictions to the flat and the background connection, by total geodesy. Koszul therefore determines the first variation of the second fundamental form from these data. Gauss gives the extrinsic quadratic term, and Codazzi gives the linear term in the tilts from its tangential derivatives. The intrinsic change to second order comes only from the restriction of the second coefficient to the flat. The induced inverse-metric term there also uses just the one-angular entries.

At a regular pair the entire plane fiber is transverse to the common section. Its quadratic cost is positive definite. Reflection negating the pole of the line is an isometry of $4g_0$ and fixes the flat pointwise. The one-angular data vanish on vectors normal to the square of the line. This follows because $u f_Y,v f_Y$ are tangent to the line and $C_0$ commutes with the reflection. Thus the reflection preserves those data along the flat, and by the preceding paragraph it preserves the first variation of the second fundamental form and the linear tilt term. Uniqueness of the minimizing tilt restricts the calculation to the square of the line.

Within the line, rotations of the three-space normal to the support fix the flat pointwise. They act simultaneously on the two normal vectors $N_{f_{Y_1}},N_{f_{Y_2}}$. The reduced coefficient is quadratic in these vectors, since the tilt covector and the variation of the second fundamental form are linear in them and the tangential second coefficient is quadratic. This quadratic is invariant under the simultaneous $SO(3)$ action by the same argument on the angular data. Its only possible terms are the two squared lengths and the inner product. It therefore suffices to evaluate it on two vectors in a single normal direction with arbitrary signed coefficients $f,g$. Their $SO(2)$ stabilizer fixes the minimizing tilt and the variation of the second fundamental form. Its fixed tangent space in the square of the line is the tangent space to $S^2\times S^2$. This product is totally geodesic in the background, so the restriction computes the full minimum.

\subsection{Two-sphere calculation}
Use an oriented three-space with orthonormal basis $e_1=n,e_2=d,e_3=N_h$ for the selected normal. On the two-sphere product let
\[
      E_i=(e_i\times b(p),e_i\times b(q))\quad(1\le i\le3),
                   \qquad E_4=\partial_\theta .
\]
The $E_i$ for $i\le3$ are left invariant on the moving-frame group, with cyclic bracket $[E_1,E_2]=E_3$, and $E_4$ commutes with them. The angular fields are exactly \eqref{Eframe}, since the unit sphere model doubles speeds. They are parallel along the flat. Put
\[
       A_1=\frac{x}{1+2Tx},\qquad A_2=\frac{1-x}{1+2T(1-x)} .
\]
In this frame the metric $4g_0$ is diagonal with entries $A_1,A_2,\ell,1$. Indeed the source map $C_0$ has eigenvalues $1+2Tx,1+2T(1-x),1+2T,1$. This follows by taking the moment of a sphere velocity $w$ at $b$, the rotation generated by $b\times w$ on this three-space. The source metrics on the two factors are one quarter of the unit sphere metrics before the overall scaling.

In the same order of normal and angular directions the covariant first coefficient, evaluated on actual vectors, has angular-normal block
\begin{equation}\label{normalblock}
    \begin{pmatrix}
        f\ell c_0 A_1 &g\ell S A_2\\
        g c_0 A_1     & f S A_2
    \end{pmatrix}.
\end{equation}
For example the two angular velocities in each factor are represented by $u/2,v/2$ for $E_3$ and $-u/2,v/2$ for $E_4$. For $E_1$ the velocities are $-S u h/2,S v h/2$, and for $E_2$ they are $-c_0u h/2,-c_0v h/2$. Substitution in \eqref{heightB}, polarization and the inverse source eigenvalues give \eqref{normalblock}. All two-angular entries are zero.

First take $f=1$, $g=0$ and write $\alpha=\ell c_0 A_1,\ \gamma=S A_2$. We use primes for $\theta$ derivatives and put
\[
 \begin{gathered}
 m_i=A_i'/(2A_i),\qquad r_i=(A_1+A_2-\ell)/(2A_i),\\
 N=(\ell-A_1+A_2)/2,\qquad \nu=(\alpha'-\gamma)/2 .
 \end{gathered}
\]
The first variations of the lowered second fundamental forms on $33,34,44$ in the normal frame $E_1,E_2$ are, respectively,
\[
                        (0,\alpha),\qquad (\nu,0),\qquad (0,\gamma').
\]
These follow from Koszul using the vanishing two-angular block. For example $[E_3,E_1]=E_2$ gives the term $-\gamma$ in $2\nu$. The fixed extrinsic second numerator is $k=\nu^2/A_1-\alpha\gamma'/A_2$ by Gauss. The normal connection along $E_3$ sends $E_1,E_2$ to $r_2 E_2,-r_1 E_1$ and along $E_4$ acts diagonally by $m_1,m_2$. Codazzi gives the linear coefficients for the two tilts of $E_3$ towards $E_1$ and $E_4$ towards $E_2$,
\[
       \rho_1=-r_2\gamma'-\nu'+m_1\nu,\qquad
       \rho_2=-r_1\nu+\alpha'-m_2\alpha .
\]
More precisely the normal covectors are $\nabla^\perp_3\dot{\mathrm{II}}_{44}-\nabla^\perp_4\dot{\mathrm{II}}_{34}$ and $\nabla^\perp_4\dot{\mathrm{II}}_{33}-\nabla^\perp_3\dot{\mathrm{II}}_{34}$. The other two coefficients vanish. Interchanging the factors and rotating by $\pi$ about $e_1$ fixes the pair and acts with signs $(+,-,-,+)$ on $E_1,E_2,E_3,E_4$. Hence it negates the two tilts just considered and fixes the other two. The two pairs decouple in the quadratic cost. The cost matrix on the first pair is
\begin{equation}\label{costheight}
 M_{11}=-A_1''/2+A_1 m_1^2,\quad M_{22}=N+r_1(N-\ell),\quad
 M_{12}=2m_2N-m_1(N-\ell)-N'.
\end{equation}
With $R_{ijkl}=4g_0(R(E_i,E_j)E_l,E_k)$ these are $R_{1414},R_{3232},R_{1432}+R_{1234}$. The last includes the term from the quadratic variation of the bivector. For example one obtains the entries by using the connection above together with
\[
 \nabla_1 E_2=(N/\ell)E_3,\quad
 \nabla_2 E_1=(N/\ell-1)E_3,\quad
 \nabla_2 E_3=(1-r_1)E_1,\quad
 \nabla_i E_i=-A_i m_i E_4\quad(i=1,2).
\]
Thus the minimum of $k+2\rho^T y+y^T M y$ is $k-\rho^T M^{-1}\rho$.

The other height uses the opposite two tilts. To see this, the map $(b(p),b(q))\mapsto(b(p),-b(q))$ is an isometry of the background on this product of spheres and replaces $\theta$ by $\pi/2-\theta$. The new frame in three-space is $-e_2,-e_1,-e_3$, so the four vector fields map to $-E'_2,-E'_1,-E'_3,-E'_4$. This carries the other two entries of \eqref{normalblock} to the first two at the complementary angle. In particular the corresponding lowered second fundamental forms for the two heights have orthogonal normal components for each tangent pair, with $33$ and $44$ in the same normal direction for each individual height. Hence the extrinsic quadratic term and the minimized tilt cost have no $fg$ term.

\subsection{The term forced by inversion}
At $r=s=0$ the $33$ entry of the second covariant coefficient from $\mathcal J+\frac12\mathcal H C_0^{-1}\mathcal H$ on $C_0$ columns is
\[
    \ell^2\{(-x+c_0^2 A_1) f^2+(-(1-x)+S^2 A_2)g^2\}.
\]
Indeed the $\mathcal J$ part follows from \eqref{twoforms} since the moments of $C_0^{-1}E_3$ are both $\ell A/2$. The other part is the squared dual norm of the first row of \eqref{normalblock}, using the normal metric $\operatorname{diag}(A_1,A_2)$. There are no contributions from the other normal directions, by the reduction above. All tangential entries are constant along $E_3$. Put
\[
        F_T(x)=-x+(1-x)A_1=-\frac{(1+2T)x^2}{1+2Tx}.
\]
The intrinsic part of the numerator for the first height is therefore $-\ell^2(F_T(x))''/2$ by \eqref{surface}. The second height has the same formula with $x$ replaced by $1-x$.

For completeness the two scalar identities giving the result are
\begin{align*}
 \det M&=\frac{4T^3 x(1-x)^2(3T+2-2Tx)}
 {(2T+1)^2(1+2Tx)^3(1+2T(1-x))^2},\\
 k-\frac{M_{22}\rho_1^2-2M_{12}\rho_1\rho_2+M_{11}\rho_2^2}{\det M}
           -\frac{\ell^2}{2}(F_T(x))''
   &=\frac{Tx+3T+2}{4(2T+1)^2(3T+2-2Tx)} .
\end{align*}
They follow by applying $\partial_\theta=2\sqrt{x(1-x)}\,\partial_x$ and clearing denominators. The accompanying script verifies these identities and separately computes the matrix and linear term by differentiating the connection in the moving frame. By \eqref{heightnorm} this proves \eqref{heightgain} for regular flags.

At an endpoint the plane fiber alone is no longer transverse. The minimum in \eqref{schur} computed on full transverse disks varies smoothly in the marked coordinates, since the Hessian on these disks remains positive definite. On nearby regular flags this gives exactly the same reduced coefficient as the plane-fiber calculation, by independence of the complement in Section~\ref{geometry}. The right side of \eqref{heightgain} is continuous up to both endpoints, so equality on the dense regular set proves the formula everywhere.

\section{Verification of the four-sphere input}\label{appfour}

Here we verify the algebra of \cite[Section 7]{LP} used in Section~\ref{S4input}, in the ordinary bivector norm. Write $W=a_0^\perp$, $m_0(v)=a_0\wedge v$, and abbreviate $L=L_4$, $R=-L^*L$, $H_0=H|_{\nu=0}$. The three bivectors in $L$ are anti-self-dual. If $Z$ generates rotation of $e_3,e_4$, then $[Z,L(v)]=L(Zv)$, as is seen on the four basis vectors, so $H$ commutes with $\operatorname{ad}_Z$. Also
\[
                  \sum_{j=1}^4 e_j\wedge L(e_j)=0 .
\]
Indeed the nonzero coefficients of $e_1\wedge e_3\wedge e_4$ are $-2,1,1$. Equivalently $\sum L(e_j)e_j=0$, by anti-self-duality.

For orthogonal supports with $\theta_4=0$, their sum contains $a_0$. Let $n\in W$ be a unit normal to this sum. Choose the first support to have the larger projection length of $a_0$, and write this projection up to scale as $a_0-w$. Complete it by an orthogonal unit vector $x$ in that support. Then $x\in W$, $w\in W\cap\{x,n\}^\perp$, $|w|\le1$. Give $W\cap x^\perp$ the orientation with $x$ first in $W$ and use its vector product. For $v\in W$ write
\[
 X_v=x\wedge v,\qquad Y_v=*_4 X_v,\qquad J_v=X_v+Y_v,
                    \qquad z=w\times n.
\]
We can use the unnormalized pair
\[
              A=m_0(x)+X_w,\qquad B=Y_n-m_0(z).
\]
Both have norm squared $1+|w|^2$. The second kills $x,n,a_0-w$ and is a rotation on their orthogonal complement. Rescaling does not affect the sign. Since $H_0$ is twice projection to the self-dual ideal, $\mathcal{K}_{H_0}=4|w|^2$. In fact $[H_0A,H_0B]=[J_w,J_n]=2J_z$, whose squared norm is $8|z|^2$, and the cubic for twice a projection is half that squared norm.

For completeness we compute the quadratic term at $w=\nu=0$. Put
\[
 U=L(n)x,\quad V=L(x)n,\quad \eta=L^*X_n=U-V,\quad
                 \eta_\perp=\eta-\langle \eta,x\rangle x .
\]
The identity for $\eta$ follows by evaluating the vanishing three-form on $n,x,v$. For anti-self-dual $D$, $D=X_{Dx}-Y_{Dx}$, hence $|D|^2=2|Dx|^2$. Use $u,v,F_A,F_B,Z_0$ from \eqref{cubic} with $D=H$ and square brackets as subscripts for homogeneous degree in $(w,\nu)$. The two inputs for the bracket expansion are
\[
 \begin{split}
 HA&=J_w+\nu L(x)+\nu m_0(L^*X_w+\nu R x),\\
 HB&=J_n-\nu m_0(\eta)-\nu L(z)-\nu^2 m_0(Rz).
 \end{split}
\]
Using $[D,m_0(a)]=m_0(Da)$ for $D\in\mathfrak{so}(W)$ and $[m_0(a),m_0(b)]=a\wedge b$, the only constant term among the five brackets is $v_{[0]}=-m_0(n)$. The degree-one parts of both $F$'s belong to $m_0(W)$, and
\[
\begin{aligned}
 u_{[1]}&=J_z+\nu[L(x),Y_n], &v_{[1]}&=J_z-\nu X_\eta,\\
 (Z_0)_{[1]}&=H_0 u_{[1]}=2J_z,\\
 (Z_0)_{[2]}&=-\nu m_0\big((J_w+\nu L(x))\eta+J_n(L^*X_w+\nu Rx)\big).
\end{aligned}
\]
In particular the constant and linear terms of $\mathcal{K}_H$ vanish. The quadratic part is the sum of
\[
\begin{aligned}
 \langle H_0v_{[1]},v_{[1]}\rangle
   &= |2z-\nu\eta_\perp|^2,\\
 \nu^2\langle Rn,n\rangle-\nu\langle L(n),u_{[1]}+2v_{[1]}\rangle
   &= -2\nu^2|U|^2+2\nu^2\langle U,V+\eta\rangle=0,\\
 \langle m_0(n),(Z_0)_{[2]}\rangle
   &=\nu\langle U,z\rangle+\nu^2(\langle U,V\rangle+|V|^2).
\end{aligned}
\]
For the second identity use $[L(x),J_n]=0$, so $[L(x),Y_n]x$ has the same projection to $x^\perp$ as $-V$. For the last one use $J_w n=z$, $J_n n=-x$, $\langle L(x),X_w\rangle=-\langle V,z\rangle$ and $|L(x)|^2=2|V|^2$. Completing the square gives
\[
 \left|2z-\nu\eta_\perp+\tfrac{\nu}{4}U\right|^2
 +\tfrac{\nu^2}{16}\big(3|U|^2+4|U+V|^2+12|V|^2\big).
\]
Simultaneous vanishing of $U,V$ would put both $n,x$ in the one-dimensional kernel of $L$. Thus this quadratic is positive definite in $(w,\nu)$ uniformly over the compact orthonormal frames. Taylor's theorem near $w=0$ and the value at $\nu=0$ elsewhere prove \eqref{Hpos} for sufficiently small positive $\nu$.

\section{A direct check at the two singular pairs}\label{appends}
The proof uses the smoothness of the full transverse minimum to pass to the endpoints. We give an additional way to test the normalization there, used in \texttt{affine-submersions.py}. This calculation at selected flags does not enter the limiting argument.

Let $e_1,e_2,e_3$ be the coordinate vectors of $\mathbb{H}^3$. At $p=e_1$ take $A=e_2e_1^*-e_1e_2^*$, with $q=e_1$ or $e_2$. Use $U=(Ap,0)$, $V=(0,Aq)$ and actual columns $I=C_0U$, $J=C_0V$ at $4g_0$. In addition to the two nonsplit tilts, of seven variables each, use the relative change
\[
  (q,Aq)\mapsto\big(\exp(tK)q,\exp(tK)Aq\big)
\]
for 14 independent choices of $[K,A]$. These 28 directions are transverse by the kernel calculation in Section~\ref{geometry}. Their numerator cost is four times \eqref{base} with the brackets replaced by their first derivatives. On the regular set one can use just the plane fiber. On the singular sets the relative change above also varies the point.

\smallskip\noindent{\bfseries\color{teal}First variation in the transverse variables.}\enspace{}
For a perturbed source flag put $X_i=\mu_i U_i$, $Y_i=\mu_i V_i$, $X=\sum X_i$, $Y=\sum Y_i$. In surface variables $u,v$ let
\[
     g=\exp(T(uX+vY)),\quad g_i=\exp(uX_i+vY_i),\qquad
     \Gamma_i=g g_i p_i,\qquad p_1=p,\quad p_2=q .
\]
Write $\widetilde U_i=g g_i U_i$, $\widetilde V_i=g g_i V_i$. These are lifts of tangent columns in the moving gauges. At the initial flag define
\[
            D=C_0^{-1}\rho\big(T^2\dot M/2+T\dot W\big),
\]
where dots denote the transverse derivative in $t$ and $M,W$ are as in Section~\ref{geometry}. The terms of first degree in $(u,v)$ in
\[
       \left.\partial_t\right|_{0}
       \big(C_0^{-1}\Gamma_u-\widetilde U,\ 
                       C_0^{-1}\Gamma_v-\widetilde V\big)
\]
are $(vD,-uD)$, using the source map at the current point. Indeed $g^{-1}\partial_ug=TX+vT^2[X,Y]/2+O(|(u,v)|^2)$ and the first-order term from the transported sum of moments before $g$ is $-vW$. The corresponding bracket of $X_i,Y_i$ acts trivially at $p_i$ since it is in the stabilizer. The second column follows by interchange.

The surface formula \eqref{surface} can now use the transported columns. To their result one adds
\[
       3\big(\partial_u\mathcal H(\widetilde V,D)
                           -\partial_v\mathcal H(\widetilde U,D)\big)
\]
at $t=u=v=0$. The extension of $D$ is immaterial. Higher surface orders in the column errors drop out since $\mathcal H$ vanishes at the initial pair and the errors vanish along the surface at $t=0$. Compute $\partial_t\partial_u\partial_v$ modulo $t^2,u^2,v^2$, repeating a direction for a repeated derivative.

\smallskip\noindent{\bfseries\color{teal}Fixed second coefficient.}\enspace{}
Denote the four covectors $(\partial_I\mathcal H)(U,\cdot)$, $(\partial_I\mathcal H)(V,\cdot)$, $(\partial_J\mathcal H)(U,\cdot)$, $(\partial_J\mathcal H)(V,\cdot)$ by $a,b,c,d$. Set $h(L)=(\partial_{C_0L}\mathcal H)(U,V)$ and use a subscript $*$ for pairing by $C_0^{-1}$. The lowered connection changes in source coordinates are $a,(b+c-h)/2,d$ since the pure blocks vanish. The cometric there is $C_0^{-1}/2$. Thus \eqref{nonlinear} and the term $\frac12\mathcal H C_0^{-1}\mathcal H$ of \eqref{sourcecoeff} contribute respectively
\[
  \tfrac12\big(|(b+c-h)/2|_*^2-\langle a,d\rangle_*\big),\qquad
  \tfrac12\big(\langle a,d\rangle_*+\langle c,b\rangle_*-|c|_*^2-|b|_*^2\big).
\]
Since the angle changes by $v-u$, $\mathcal J$ contributes $4z(n_1-n_2)$ for $n_j=|b_j^*A b_j|^2$.

\smallskip\noindent{\bfseries\color{teal}Test data.}\enspace{}
For this test of \eqref{heightgain} one is free to use other rank-one matrices. Take $T=20$ and
\[
     b_1=(1+i+2j,-1+j+k,1+2i-k)^t,\qquad
     b_2=(2-j+k,1+2j-i,3k)^t .
\]
Then $n_1=68$, $n_2=144$. With the 28-variable cost matrix $Q$ and the mixed derivative column $m$, subtract $\tfrac14 m^t Q^{-1}m$ from the fixed coefficient. All 28 pivots are positive at each test. The exact minimized numerators in the frame $I,J$ are
\[
\begin{array}{c|c|c}
 & p=q & p\perp q\\ \hline
 \text{direct calculation} & 6652/11 & 4372/11\\
 4(1+2T)^2\mathcal B_{0,0} & 68+144\cdot41/11 &144+68\cdot41/11
\end{array}
\]
as required by \eqref{heightgain} and the squared change of basis from \eqref{Eframe}.

\clearpage
\section{Testing the two polarization signs}\label{testsigns}
In \eqref{mixedD} take $y=(i,0)^t$ with line generator $(1,0)^t$ and
\[
 A_*=\operatorname{diag}(-j,-j),\qquad B_*=\sigma\operatorname{diag}(-j,j),\qquad \sigma=\pm1 .
\]
Choose the orientation as in Section~\ref{S4input}, with $a_0=-n_y$. Then $\theta_4=-\sigma$ and $b(y)=\sigma$. Since $F(i)=0$ and $d_y=-1$, we are on \eqref{cancel} with $\chi=1$ and $s(y)=0$. For this check put $C_1=1$.

\smallskip\noindent{\bfseries\color{teal}The sphere tensor.}\enspace{}
At $\tau=0$ the normalized quaternion and its first velocity are
\[
  u_\phi=i\cos\phi+k\sin\phi,\qquad
  v_\phi=-i\sin\phi+k\cos\phi,\qquad \phi=u+\sigma v .
\]
The second velocity is $\sigma v_\phi$. On this circle $t=y_{\rm sph}=0$, where $y_{\rm sph}$ denotes the $j$ coordinate on $S^3$. Both $A$ and $H$ in the proof of Lemma~\ref{spherelemma} vanish on the whole circle for $s=0$, and $R=0$. Thus \eqref{explicitB} reduces to $\eta^2D(\sin\phi)$. Polarization gives the factor $\sigma$ from the second velocity. Since $\partial_u\partial_v$ gives a second factor $\sigma$, we obtain
\[
 \left.\partial_u\partial_v\right|_0
       \big(\sigma\eta^2D(\sin(u+\sigma v))\big)
 =\sigma^2\eta^2D''(0)=\frac{5}{67108864}.
\]
This is the value of $\mathcal D_0 J_*$ for either choice of sign.

\smallskip\noindent{\bfseries\color{teal}The projected surface.}\enspace{}
For an independent affine test take $r=7/24$, $\zeta=r y$, $E=20I+r\mathsf P$. The compressed rotations commute, so the central surface is flat. On the first quaternionic coordinate the compression multiplies each generator by $1/(1+r^2)$, by the two lower-block factors in \eqref{compressed}. Hence \eqref{kformula} gives the angle $r(u+\sigma v)/(1+r^2)$. With $\zeta_k$ the $k$ component of the first pole coordinate, we have at the origin
\[
  \zeta_k=0,\qquad
  \partial_u(\zeta_k/r)=\frac{r}{1+r^2},\qquad
  \partial_v(\zeta_k/r)=\frac{\sigma r}{1+r^2}.
\]
To test the linear term of \eqref{surface}, the script uses a mixed entry
$\sigma(5\eta^2/32)(\zeta_k/r)^2$ with coefficient $r^5$. This has the required tangential two-jet and zero full first jet at the center. The contribution to the numerator is therefore
\[
       \frac{5\eta^2}{16}\frac{r^7}{(1+r^2)^2}.
\]
The script also adds $\lambda f K_r$ with $\lambda=2r^2$, using constant mixed entry
$\Theta_r=\sigma r^2/(1+r^2)-\sigma r^2=-\sigma r^4/(1+r^2)$ in the affine frame. By \eqref{DSK} the additional numerator is $\lambda^2\Theta_r^2$. Subtracting this term and multiplying by $(1+r^2)^2/r^7$ recovers $5/67108864$ for both signs.

\clearpage
\begingroup
\pdfbookmark[1]{References}{bibliography}
\fontsize{9}{11}\selectfont

\clearpage
\normalsize
\pdfbookmark[1]{Checking the calculations}{checkcalc}
\section*{Checking the calculations}
\noindent The three scripts in the accompanying \texttt{verification} folder use Python~3 and SymPy with assertions enabled. They check finite calculations in exact arithmetic. The geometric reductions and uniform estimates are proved in the text.

\smallskip\noindent{\bfseries\color{teal}Symbolic verification.}\enspace{}
Run \texttt{python verify-submersions.py} to check the following calculations.
\begin{enumerate}
\setlength{\itemsep}{2pt}
\item The group numerator after taking the quotient, and the rank-one changes of the cubic and defect in Section~\ref{algebra}.
\item The full quadratic on $\ker\dot\theta_0$ at the model of $\mathcal{B}$ and the square completion \eqref{Bsquares}, using quaternionic matrices acting on $\mathbb{R}^{12}$.
\item The Fourier moments, velocity degree, second derivative and constants in Lemma~\ref{spherelemma}.
\item The trace condition and circle action for $L_4$, and the squares in Appendix~\ref{appfour} for a general anti-self-dual map with that trace condition.
\item The derivatives at the representative of $\mathcal{D}$ and the reduced coefficient $18013/572000$ in Appendix~\ref{appD}.
\item The Koszul calculation with four tilt variables and two heights, including the term from inversion and the reduced coefficient in Appendix~\ref{appheight}.
\item The limiting inequalities of Lemmas~\ref{realplane} and \ref{atpole}, and the scaled acceleration \eqref{accel}.
\end{enumerate}

\smallskip\noindent{\bfseries\color{teal}Full transverse spaces.}\enspace{}
Run \texttt{python transverse-submersions.py}. Independent conjugations of the two marked tangent vectors and the 14 opposite-factor tilts span the 44 flag directions. The script forms the full cost in \eqref{base} and checks ranks $24,26,28$ at representatives of $\mathcal D,\mathcal O,\mathcal C$, including both common endpoints. It recovers $18013/572000$ without averaging and the squared dual norm $41/44000$ in \eqref{mineq}.

\smallskip\noindent{\bfseries\color{teal}Coordinate and endpoint tests.}\enspace{}
Run \texttt{python affine-submersions.py}. It differentiates metric matrices in quaternionic affine charts and compares the resulting curvature with \eqref{exact} at a split and a tilted plane. Further tests isolate individual terms.
\begin{itemize}
\setlength{\itemsep}{2pt}
\item With $h=\tau=0$ and a test injection satisfying \eqref{traceL}, the leading numerator divided by $r^7$ at the model of $\mathcal{B}$ is $6$, or $13/2$ after motion to first order by $\delta m((0,1)^t)$.
\item Near $\mathcal{A}$ a test tensor has $\mathcal D_0 J_*=4$. Reversing its sign separates the linear term of order $r^7$ from a quadratic term of order $r^8$. Appendix~\ref{testsigns} tests both polarization signs.
\item At $\cos\theta=7/25$ the script uses \eqref{smoothheight} and computes the full $28\times28$ plane cost and reduced numerator including inversion. The result agrees exactly with \eqref{heightgain}.
\item At coincident and cut pairs it tests the motion term of \eqref{mincoeff}. A separate calculation on lifted surfaces minimizes in all 28 transverse variables as in Appendix~\ref{appends}.
\end{itemize}
\endgroup

\par\vfill
\noindent\begin{minipage}{\linewidth}
\pdfbookmark[1]{Author information}{authorinfo}
{\color{shade}\hrule height 0.35pt}
\vspace{9pt}
\raggedright
Chongqing University of Technology\par
\vspace{5pt}
\begin{tabular}{@{}l@{\hspace{1.5em}}l@{\hspace{1.5em}}l@{}}
\textbf{Kefeng Liu} & \textbf{Hao Xu} & \textbf{Yanhui Zhi}\\[1pt]
\small\href{mailto:kefengliu@cqut.edu.cn}{kefengliu@cqut.edu.cn} &
\small\href{mailto:haoxu@cqut.edu.cn}{haoxu@cqut.edu.cn} &
\small\href{mailto:zhiyh@cqut.edu.cn}{zhiyh@cqut.edu.cn}
\end{tabular}
\end{minipage}\par
\end{document}